\documentclass[11pt]{article}
\usepackage{amsmath,amsthm}
\usepackage{amssymb,mathrsfs}
\usepackage{bm,mathtools}
\usepackage{graphics}
\usepackage{tikz}
\usepackage{float}
\usepackage{enumitem}
\usetikzlibrary{calc,positioning,arrows.meta}
\usepackage{booktabs,needspace,array}

\usepackage{xcolor}

\usepackage{geometry}
\usepackage[hidelinks,pagebackref]{hyperref}
\hypersetup{pdftitle={Non-Hamiltonian 1-tough, 3-connected (P2 union 4P1)-free graphs},
  pdfkeywords={Hamiltonian cycle, toughness, forbidden induced subgraph, Petersen graph}}

\makeatletter
\def\@seccntDot{.}
\def\@seccntformat#1{\csname the#1\endcsname\@seccntDot\hskip 0.5em}
\renewcommand\section{\@startsection{section}{1}{\z@}%
	{18\p@ \@plus 6\p@ \@minus 3\p@}%
	{9\p@ \@plus 6\p@ \@minus 3\p@}%
	{\large\bfseries\boldmath}}
\renewcommand\subsection{\@startsection{subsection}{2}{\z@}%
	{12\p@ \@plus 6\p@ \@minus 3\p@}%
	{3\p@ \@plus 6\p@ \@minus 3\p@}%
	{\bfseries\boldmath}}
\renewcommand\subsubsection{\@startsection{subsubsection}{3}{\z@}%
	{12\p@ \@plus 6\p@ \@minus 3\p@}%
	{\p@}%
	{\bfseries\boldmath}}
\makeatother

\usepackage{microtype}

\newcommand{\keywords}[1]{%
  \par\medskip
  \noindent{\small\textbf{Keywords:} #1\par}
}

\newcommand{\msc}[1]{%
  \par\smallskip
  \noindent{\small\textbf{MSC:} #1\par}
  \medskip
}

\theoremstyle{plain}
\newtheorem{theorem}{Theorem}[section]
\newtheorem{lemma}[theorem]{Lemma}
\newtheorem{corollary}[theorem]{Corollary}
\newtheorem{proposition}[theorem]{Proposition}

\theoremstyle{definition}

\numberwithin{equation}{section}
\allowdisplaybreaks
\title{Non-Hamiltonian $1$-tough, $3$-connected $(P_2\cup 4P_1)$-free graphs}

\author{
	Hechao Liu\thanks{Corresponding author. School of Mathematics and
    Statistics, Hubei Normal University, Huangshi 435002, P.R. China.\
    Email: \nolinkurl{hechaoliu@yeah.net}.}
	\and
    Zenan Du\thanks{School of Mathematics and Statistics, Shanxi University,
    Shanxi 030006, P.R. China.\ Email: \nolinkurl{duzn@sxu.edu.cn}.}
}

\date{}

\begin{document}
\maketitle
\vspace{-0.8em}

\begin{abstract}
In this paper, we characterize the non-Hamiltonian $1$-tough
$3$-connected $(P_2\cup4P_1)$-free graphs, solving one open problem of
Sanka (Graphs and Combinatorics (2026) 42:82). There are precisely
two such graphs: the Petersen graph and the graph obtained from it
by replacing a vertex with a triangle and joining its former
neighbors to distinct vertices of the triangle.
\end{abstract}

\keywords{Hamiltonian cycle; toughness; forbidden induced subgraph; Petersen graph}
\msc{05C45, 05C38, 05C40}

\section{Introduction}\label{sec:introduction}

All graphs are finite and simple. Let $n=|V(G)|$, and let
$c(G)$, $\alpha(G)$, $\kappa(G)$ and $\delta(G)$ denote the number
of components, independence number, connectivity and minimum
degree of $G$, respectively. For $t>0$, $G$ is $t$-tough if
$|X|\ge t c(G-X)$ for every $X\subseteq V(G)$ with $c(G-X)\ge2$.
Let $\tau(G)=\min\{|X|/c(G-X):c(G-X)\ge2\}$ for noncomplete $G$
and $\tau(K_n)=\infty$.
Chv\'atal~\cite{Chvatal} conjectured that there exists $t_0>0$
such that every $t_0$-tough graph of order at least three is Hamiltonian.
Bauer et al.~\cite{BauerBV} showed that such a $t_0$ is at least $9/4$.
For a survey on toughness, see~\cite{BauerBS}.

Let $P_j$ denote the path on $j$ vertices and $kR$ the disjoint
union of $k$ copies of $R$. A graph is $R$-free if it has no induced
subgraph isomorphic to $R$.
By Chv\'atal and Erd\H{o}s~\cite{ChvatalErdos}, a graph $G$ of order
at least three is Hamiltonian if $\alpha(G)\le\kappa(G)$.
Bigalke and Jung~\cite{BigalkeJung} showed that a $1$-tough graph
with $\kappa(G)\ge3$ and $\alpha(G)\le\kappa(G)+1$ is Hamiltonian
unless it is the Petersen graph. Li et al.~\cite{LiBZ} studied
Hamiltonicity of $1$-tough graphs with forbidden induced subgraphs.
Table~\ref{tab:known} lists sufficient conditions for
Hamiltonicity of $(P_2\cup kP_1)$-free graphs.

\begin{table}[htbp]
\centering
\caption{Sufficient conditions for Hamiltonicity when $k\ge4$.}
\label{tab:known}
\small
\begin{tabular}{lccc}
\toprule
Reference & $\tau(G)\ge$ & $\kappa(G)\ge$ & Additional hypotheses \\
\midrule
Shi--Shan~\cite{ShiShan} & $4$ & $2k$ & --- \\
Xu--Li--Zhou~\cite{XuLZ} & $1$ & $2k-2$ & --- \\
Ota--Sanka~\cite{OtaSanka} & $1$ & $k$ & $\delta(G)\ge3(k-1)/2$ \\
Hu--Wang--Shen~\cite{HuWS} & $1$ & $k$ & $\delta(G)\ge(7k-6)/5$ \\
Sanka~\cite{Sanka} & $1$ & $k-1$ & $n\ge k^2+k+1$, $\delta(G)\ge k$ \\
\bottomrule
\end{tabular}
\end{table}

See also~\cite{Liu,XuCDT} for Hamilton-connectedness.
Sanka~\cite{Sanka} posed the following open problem.

\medskip
\noindent\textbf{Problem~\cite{Sanka}.}
Is it possible to characterize a non-hamiltonian $1$-tough and
$3$-connected $(P_2\cup4P_1)$-free graph?
\medskip

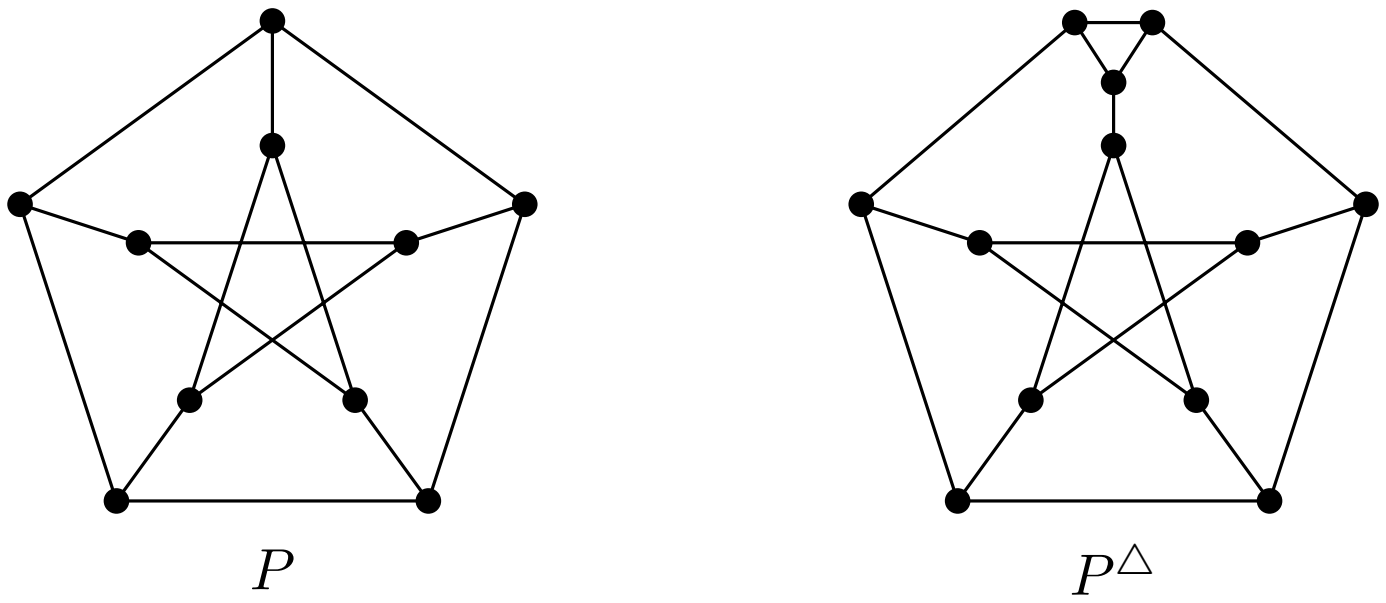
\begin{figure}[htbp]
\centering
\begin{tikzpicture}[scale=1.07,every path/.style={line width=.60pt}]
  \foreach \shift in {0,5.2}{
    \begin{scope}[xshift=\shift cm]
      \foreach \i in {0,...,4}{
        \coordinate (a\i) at ({90+72*\i}:1.64);
        \coordinate (b\i) at ({90+72*\i}:.87);
      }
      \draw (b0)--(b2)--(b4)--(b1)--(b3)--cycle;
      \draw (a1)--(a2)--(a3)--(a4);
      \foreach \i in {1,...,4}{\draw (a\i)--(b\i);}
      \ifdim\shift pt=0pt
        \draw (a1)--(a0)--(a4) (a0)--(b0);
        \fill (a0) circle (2.25pt);
        \node at (0,-1.75) {$P$};
      \else
        \coordinate (p) at (-.24,1.63);
        \coordinate (q) at (.24,1.63);
        \coordinate (r) at (0,1.26);
        \draw (a1)--(p)--(q)--(a4) (p)--(r)--(q) (r)--(b0);
        \foreach \v in {p,q,r}{\fill (\v) circle (2.25pt);}
        \node at (0,-1.75) {$P^\triangle$};
      \fi
      \foreach \i in {1,...,4}{\fill (a\i) circle (2.25pt);}
      \foreach \i in {0,...,4}{\fill (b\i) circle (2.25pt);}
    \end{scope}
  }
\end{tikzpicture}
\caption{The graphs $P$ and $P^\triangle$.}
\label{fig:exceptions}
\end{figure}

\Needspace{5\baselineskip}
Let $P$ be the Petersen graph with vertex set $\binom{\{1,2,3,4,5\}}{2}$,
in which disjoint pairs are adjacent. Let $P^\triangle$ be the graph
obtained from $P$ by replacing a vertex by a triangle and joining
its three former neighbors to distinct vertices of the triangle
(see Figure~\ref{fig:exceptions}). We prove the following theorem.

\begin{theorem}\label{main}
Let $G$ be a $1$-tough $3$-connected $(P_2\cup4P_1)$-free graph. Then $G$
is non-Hamiltonian if and only if $G\cong P$ or $G\cong P^\triangle$.
\end{theorem}

\begin{corollary}\label{cor:threshold}
Every $1$-tough $3$-connected $(P_2\cup4P_1)$-free graph with $n\ge13$
is Hamiltonian. The bound is sharp.
\end{corollary}
\begin{proof}
This follows from Theorem~\ref{main} and $|V(P^\triangle)|=12$.
\end{proof}

\begin{figure}[htbp]
\centering
\begin{tikzpicture}[>=Latex, node distance=5mm,
  every node/.style={font=\small,align=center},
  schemebox/.style={draw,rounded corners=1pt,minimum height=7mm,
    inner sep=3pt}]
\node[schemebox] (start) {Minimum counterexample $G$};
\node[schemebox,below left=8mm and 6mm of start] (large) {$n\ge17$};
\node[schemebox,below right=8mm and 6mm of start] (small) {$n\le16$};
\node[schemebox,below=of large] (tight) {No tight cut};
\node[schemebox,below=of tight] (sep) {Every $3$-cut isolates a vertex};
\node[schemebox,below=of sep] (degree) {$\alpha(G)\le6$; each vertex of degree\\at least four has a cubic neighbor};
\node[schemebox,below=of degree] (contr) {$n\le16$, contradiction};
\node[schemebox,below=of small] (enum) {Enumeration};
\node[schemebox,below=of enum] (out) {$G\cong P$ or $P^\triangle$, contradiction};
\draw[->] (start.south) -- ++(0,-2mm) -| (large.north);
\draw[->] (start.south) -- ++(0,-2mm) -| (small.north);
\foreach \a/\b in {large/tight,tight/sep,sep/degree,degree/contr,small/enum,enum/out}
  \draw[->] (\a) -- (\b);
\end{tikzpicture}
\caption{Proof of Theorem~\ref{main}.}
\label{fig:scheme}
\end{figure}
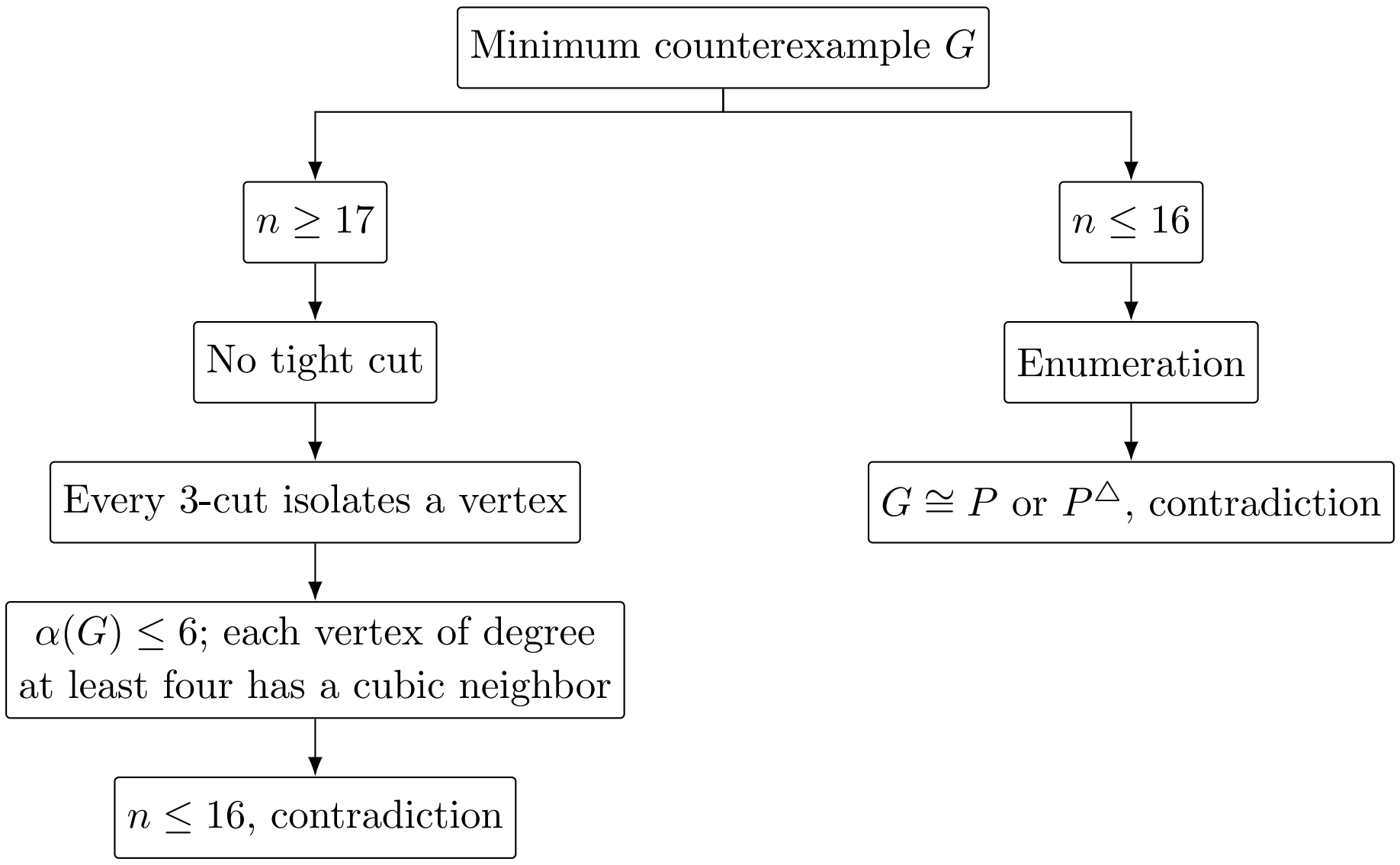

The proof reduces the problem to $n\le16$; these cases are
checked by computer (Figure~\ref{fig:scheme}).

\section{Preliminaries}\label{sec:prelim}

Let $N_G(v)$ denote the neighborhood of $v$.
For $X,Y\subseteq V(G)$, let
$N_G(X)=\{v\in V(G)\setminus X:N_G(v)\cap X\ne\emptyset\}$,
$N_G[X]=X\cup N_G(X)$ and $N_Y(X)=N_G(X)\cap Y$.
We omit the subscript $G$ when there is no ambiguity and write
$N_Y(v)$ for $N_Y(\{v\})$. For disjoint $X,Y$, let $E_G(X,Y)=\{xy\in E(G):x\in X,\ y\in Y\}$,
$e_G(X,Y)=|E_G(X,Y)|$ and $\alpha(X)=\alpha(G[X])$. The sets
$X,Y$ are anticomplete if $e_G(X,Y)=0$. Note that $G$ is
$(P_2\cup4P_1)$-free if and only if
$\alpha(G-(N[u]\cup N[v]))\le3$ for all $uv\in E(G)$. We use Menger's, K\H{o}nig's and Hall's theorems~\cite{Diestel}.
The following lemma is due to Bondy and Chv\'atal~\cite{BondyChvatal}.

\begin{lemma}\label{lem:closure}\cite{BondyChvatal}
Let $H$ be a graph on $h\ge3$ vertices and $uv\notin E(H)$.
If $d_H(u)+d_H(v)\ge h$, then $H$ is Hamiltonian if and only if
$H+uv$ is Hamiltonian.
\end{lemma}

\begin{proposition}\label{prop:examples}
The graphs $P$ and $P^\triangle$ are $1$-tough, $3$-connected,
$(P_2\cup4P_1)$-free, and non-Hamiltonian.
\end{proposition}
\begin{proof}
For $i\in\mathbb Z_5$, put $A_i=\{i,i+2\}$, $B_i=\{i+3,i+4\}$
and $M=\{A_iB_i:i\in\mathbb Z_5\}$. Then
$E(P)=M\cup\{A_iA_{i+1},B_iB_{i+2}:i\in\mathbb Z_5\}$. For $|X|\le2$, if $X$ misses one pentagon, each vertex
of the other outside $X$ has a neighbor on it via $M$.
If $X$ meets both, the remaining paths are joined by at least
three edges of $M$. Thus $\kappa(P)=3$.

Let $K$ be the triangle replacing $v$ in $P^\triangle$.
For $|X|\le2$ and $X\cap K=\emptyset$, contract $K$ in $P^\triangle-X$.
Otherwise $P-v-(X\setminus K)$ is connected and has a neighbor
in $K-X$. Thus $\kappa(P^\triangle)=3$. For both cubic $3$-connected graphs,
$3c(G-X)\le |E_G(X,V(G)\setminus X)|\le3|X|$ whenever $X$ is
a cut, so $\tau(G)\ge1$.

If $D$ is a Hamiltonian cycle of $P$, then $|E(D)\cap M|\in\{2,4\}$.
For $|E(D)\cap M|=2$, the indices of the two edges differ by
$\pm1$ and $\pm2$ modulo five, impossible. For $|E(D)\cap M|=4$,
assume $A_0B_0\notin E(D)$. Then $D$ consists of
$M-\{A_0B_0\}$ and the edges of the paths
$A_1A_0A_4,A_2A_3,B_2B_0B_3,B_1B_4$, forming two cycles. A Hamiltonian cycle of
$P^\triangle$ uses exactly two edges leaving $K$ and contracts
to a Hamiltonian cycle of $P$.

Four distinct pairwise intersecting $2$-subsets have a common
element, since no fourth pair meets all of $\{a,b\},\{a,c\},\{b,c\}$.
Thus $\alpha(P)=4<\alpha(P_2\cup4P_1)=5$.

For $xy\in E(P^\triangle)$, put $J=P^\triangle-(N[x]\cup N[y])$.
If $\{x,y\}\cap K=\emptyset$, $J-K$ is an induced subgraph of
the $2K_2$ on the four pairs with one element in $x$ and one in $y$.
Thus $\alpha(J)\le3$. If $x,y\in K$ and $\alpha(J)\ge4$, four
independent vertices are pairs with a common element outside $v$.
Two are neighbors of $v$ in $P$, so one is adjacent to $x$ or $y$,
a contradiction. If $x\in K$, $y\notin K$, an independent $4$-set
in $J$ together with $y$ contradicts $\alpha(P)=4$.
\end{proof}

\section{Vertex cuts}\label{sec:cuts}
\subsection{Tight cuts}\label{sec:new6tight}

A cut $T$ is \emph{tight} if $c(G-T)=|T|$. Call the vertices of $T$
terminals. A component $C$ of $G-T$ supports $\{s,t\}\subseteq T$
if there is an $s$--$t$ path with interior $V(C)$. Let $\mathcal C$
be the set of components of $G-T$. A cycle $D$ on $T$ and a
bijection $f:E(D)\to\mathcal C$ with $f(st)$ supporting $\{s,t\}$
for every $st\in E(D)$ yield a Hamiltonian cycle of $G$.

\begin{theorem}\label{thm:new6tight}
Let $G$ be a $1$-tough $3$-connected $(P_2\cup4P_1)$-free graph with $n\ge17$. If $G$ has a tight cut, then $G$ is Hamiltonian.
\end{theorem}

\begin{lemma}\label{lem:new6multi}
In a complete multipartite graph of order $n\ge2$, two specified
distinct vertices are the ends of a spanning path if and only if
$2n_j-e_j\le n-1$
for every part $j$, where $n_j$ is its size and $e_j$ is the number
of specified vertices in it.
\end{lemma}
\begin{proof}
Necessity follows by counting edges incident with a part.
For sufficiency, put $d_j=2n_j-e_j$. Since
$\sum_jd_j=2(n-1)$ and $\max_jd_j\le n-1$, there is a loopless
multigraph $M$ with degree sequence $(d_j)$: repeatedly decrease
the two largest positive entries by one and add the corresponding
edge. At each step, $\sum_j d_j=2s$, $\max_j d_j\le s$ imply that
the new sum is $2(s-1)$ and the new maximum is at most $s-1$.

Choose $M$ with $c(M)$ minimum. If $c(M)>1$, then
$|E(M)|=n-1\ge |V(M)|-1$, so some component contains an edge
$ab$ which is not a bridge. Let $cd$ be an edge of another component.
Replacing $ab,cd$ by $ac,bd$ decreases $c(M)$ without changing its
degree sequence, a contradiction. An Euler trail of $M$ joining the specified parts (starting in
that part if they coincide) visits part $j$ exactly $n_j$ times.
Replacing these occurrences by the vertices of each part gives
the required spanning path.
\end{proof}

For a largest part $L$, put $p=|L|$ and $q=n-p$.
Table~\ref{tab:multipartite} follows from Lemma~\ref{lem:new6multi}.
A graph is complete multipartite if and only if it is
$(P_2\cup P_1)$-free.

\begin{table}[htbp]
\centering
\caption{Permissible ends in a complete multipartite graph.}
\label{tab:multipartite}
\begin{tabular}{ll}
\toprule
Part sizes & Condition on the distinct ends $x,y$ \\
\midrule
$p=q+1$ & $\{x,y\}\subseteq L$ \\
$p=q$ & $\{x,y\}\cap L'\ne\emptyset$ for every part $L'$ of size $p$ \\
$p<q$ & Any $x,y$ \\
$p>q+1$ & No spanning path \\
\bottomrule
\end{tabular}
\end{table}

\begin{lemma}\label{lem:new6clique}
Suppose $T$ is a three-vertex cut of a $3$-connected graph and
$C$ is a component of $G-T$. If $C$ is a clique, it supports
every pair of terminals. If $\alpha(C)\le2$, it supports at least
one pair.
\end{lemma}
\begin{proof}
By $3$-connectivity, $N_T(C)=T$. If $C$ is a clique of order
at least two and some $s,t\in T$ do not have distinct neighbors in $C$,
then $N_C(s)=N_C(t)=\{w\}$, so $\{w\}\cup(T\setminus\{s,t\})$
is a $2$-cut. If $|C|=1$, it supports all three pairs.

Suppose that $C$ is not a clique and $\alpha(C)\le2$. If $u$ is
a cutvertex of $C$, then $C-u$ consists of two cliques. For each component $D$ of $C-u$, $|N_T(D)|\ge2$. If
$N_D(u)=\{w\}$ and $|D|>1$, then $|N_T(D-w)|\ge2$ by
$3$-connectivity. Thus for each $D$ there are at least two choices
of $t\in T$ such that $D$ has a spanning path joining a neighbor
of $u$ to a neighbor of $t$ (possibly the same vertex if $|D|=1$).
Joining the two paths at $u$ gives a path between distinct terminals.

If $C$ is $2$-connected, let $P$ be a longest path of $C$
whose ends have distinct neighbors in $T$, with $|V(P)|\ge2$.
Suppose $D$ is a component of $C-V(P)$ and put $A=N_P(D)$,
$|A|\ge2$. No two members of $A$ are consecutive on $P$. For either
orientation, $A^+=\{x^+:x\in A,\ x^+\text{ exists}\}$ is
anticomplete to $D$ and independent: an edge $x^+y^+$ permits
replacing $xx^+,yy^+$ by $x^+y^+$ and an $x$--$y$ path through
$D$, extending $P$ with the same ends. Thus $|A^+|\le1$ by
$\alpha(C)\le2$; reversing $P$ gives $|A^-|\le1$. Hence $A$
consists of the two ends. If $N_T(D)\ne\emptyset$, we can extend
$P$ at one end; otherwise $A$ is a $2$-cut of $G$.
\end{proof}

\begin{lemma}\label{lem:new6twoisolates}
Let $G$ be a $1$-tough $3$-connected $(P_2\cup4P_1)$-free graph with $n\ge17$. If a tight cut $T$ of size three leaves two
singletons and a component $C$, then $C$ supports a pair of terminals.
\end{lemma}
\begin{proof}
We have $|C|\ge12$ and $C$ is $(P_2\cup2P_1)$-free.
By toughness, for $S\subseteq V(C)$,
\begin{equation}\label{eq:new6scatter}
                       c(C-S)\le |S|+1.
\end{equation}

\smallskip
\noindent\textbf{Case 1.} $C$ has a cutvertex.
Let $u$ be a cutvertex. By \eqref{eq:new6scatter}, $c(C-u)=2$.
If both components have edges, both are cliques since $C$ is
$(P_2\cup2P_1)$-free; apply Lemma~\ref{lem:new6clique}. Otherwise the components are $\{x\}$ and a complete
multipartite graph $D$. Put $U=N_D(u)$ and $W=N_D(T)$.
By $3$-connectivity, $U,W\ne\emptyset$, $|U\cup W|\ge2$ and
$|N_T(x)|\ge2$. It suffices to find a spanning $a$--$b$ path of $D$ with
$a\in U$, $b\in W$ and $a\ne b$.

Let $L$ be a largest part of $D$, $Q=V(D)\setminus L$,
$p=|L|$, $q=|Q|$. By \eqref{eq:new6scatter} for $Q\cup\{u\}$,
$p\le q+1$. If $p=q+1$, the three possible obstructions to
distinct vertices in $L\cap U$ and $L\cap W$ are excluded by
\begin{equation}\label{eq:contacts}
\begin{array}{rcll}
 L\cap U=\emptyset &\Rightarrow& c(C-Q)\ge p+1>q+1,&\eqref{eq:new6scatter},\\
 L\cap W=\emptyset &\Rightarrow& c(G-Q-u)\ge p+1>q+1,&\tau(G)\ge1,\\
 |L\cap(U\cup W)|\le1 &\Rightarrow& c(G-Q)\ge p>q,&\tau(G)\ge1.
\end{array}
\end{equation}
Hence there are distinct $a\in L\cap U$ and $b\in L\cap W$.
If $p=q$, every part of size $p$ meets $U\cup W$ by toughness.
Choose distinct $a\in U$ and $b\in W$ meeting every such part.
If $p<q$, choose any distinct $a\in U,b\in W$.
Apply Lemma~\ref{lem:new6multi}.

\smallskip
\noindent\textbf{Case 2.} $C$ is $2$-connected.

Let $P$ be a longest path of $C$ whose ends are adjacent to
distinct $t_1,t_2\in T$. If $D$ is a component of $C-V(P)$,
put $A=N_P(D)$. Then $|A|\ge2$, and $A^+,A^-$ are independent
and anticomplete to $D$ (see the proof of Lemma~\ref{lem:new6clique}). If $D$ contains an edge,
$(P_2\cup2P_1)$-freeness gives $|A^+|,|A^-|\le1$, so $A$
consists of the ends of $P$. If $N_T(D)\ne\emptyset$, we can extend $P$; otherwise $A$ is
a $2$-cut. Thus $C-V(P)$ is independent.

Take $x\in C-V(P)$, and list $N_C(x)=\{a_1,\ldots,a_k\}$ in path
order, $k\ge2$. Put $Y=\{a_i^+:a_i^+\text{ exists}\}$ and
$Z=\{a_i^-:a_i^-\text{ exists}\}$. If $|Y|=|Z|=1$, then $k=2$, $x$ is adjacent to both ends of $P$,
and $N_T(x)\ne\emptyset$. Thus $P$ can be extended, a contradiction.
Hence $\max\{|Y|,|Z|\}\ge2$. By $(P_2\cup2P_1)$-freeness, $J=C-N_C[x]$ is complete
multipartite, with each of $Y,Z$ contained in a part.

Suppose $|Y|\ge2$, $y_i=a_i^+$ and
$w=y_i^+\in J$. As $Y$ lies in one part, $wy_j\in E(C)$ for
$j\ne i$. Write $p\overleftarrow P q$ for the segment traversed
backwards, including its ends. Replace the indicated subpath of $P$ by a path through $x$
instead of $y_i$:
\begin{equation}\label{eq:exchange}
\begin{array}{rcll}
 a_i,y_i,w,\ldots,a_j,y_j
 &\longmapsto& a_i,x,a_j\overleftarrow P w,y_j,&i<j,\\
 a_j,y_j,\ldots,a_i,y_i,w
 &\longmapsto& a_j,x,a_i\overleftarrow P y_j,w,&j<i.
\end{array}
\end{equation}
Reverse $P$ to obtain the analogous exchanges for $Z$.
Suppose $Y,Z$ are in different parts, so $Y\cap Z=\emptyset$.
If $k\ge3$, use \eqref{eq:exchange} with $(i,j)=(2,1)$.
The edge $za_2$ ($z=a_2^-$) remains, since $z,a_2\notin Y$.
Replace it by $zy_2a_2$, extending $P$, a contradiction.

Thus $k=2$. If neither end belongs to $N_C(x)$, omit $z=a_2^-$
by the reversed exchange. As $Y\cup\{a_2\}\subseteq N_C(z)$ and
the omitted vertices are independent, $z$ has at least three
neighbors on the new path. The case $k\ge3$ applies to $z$.

Otherwise assume $a_2$ is the last vertex and $a_1$ is not
the first. Since $d_G(x)\ge3$ and $P$ is longest, $N_T(x)=\{t_1\}$.
Omit $z=a_2^-$ by the reversed exchange. If $d_C(z)\ge3$,
apply the case $k\ge3$. Otherwise $N_C(z)=\{a_2,y\}$, where
$Y=\{y\}$. The only vertices between $a_1,a_2$ are $y,z$.
Since $N_J(z)=\{y\}$, the initial segment before $a_1$
lies in one part of $J$ and consists of a single vertex $u$.
Then $xa_1uyza_2$ is a longer path with distinct terminal neighbors. Hence we may choose $P,x$ with $Y\cup Z\subseteq L$
for a part $L$ of $J$.
Put $I=L\cup\{x\}$ and $R=V(C)\setminus I$. Every other omitted vertex lies in $J$, since the omitted vertices
are independent. If $u\notin L$ is another omitted vertex, then $Y\cup Z\subseteq N(u)$.
Orient $P$ so $|Y|\ge2$ and replace $a_iy_i,a_jy_j$ by
$a_i x a_j,y_i u y_j$, respectively, obtaining a longer path
with the same ends.

We show that $P$ alternates between $I$ and $R$. Since $I$ is
independent, suppose an edge of $P$ has both ends in $R$. Neither is an
attachment, since all path neighbors of attachments lie in $L$.
The edge lies in a maximal subpath of $P$ contained in $J$. Orient
$P$ so this subpath follows an attachment and there are at least
two attachment successors: for an internal subpath one may use
either orientation with two successors, and for an end subpath the
orientation into it has all $k$ successors. Write $y_i$ for the
first vertex of this subpath. The exchange above can omit $y_i$.
The edge with both ends in $R$ survives, and both ends lie in
$J-L$, so inserting $y_i$ on that edge extends the path.

Since $R\subseteq V(P)$ and $x\in I\setminus V(P)$,
$|I|\ge |I\cap V(P)|+1\ge |R|$. By \eqref{eq:new6scatter},
$m:=|I|=c(C-R)\le|R|+1$. Since $|C|\ge12$, $m\ge6$.
Each $r\in R$ has a neighbor in $I$, and $C$ is
$(P_2\cup2P_1)$-free. By $2$-connectivity of $C$,
we obtain $|N_I(r)|\ge m-1$ for $r\in R$ and
$|N_R(i)|\ge2$ for $i\in I$.
If $m=|R|+1$, K\H{o}nig's theorem and toughness give a
matching of size two between $I$ and $T$: if $e_G(I,T)=0$
or one vertex in $I$ covers all cross edges, $c(G-R)\ge m>|R|$;
if $t\in T$ covers them, $c(G-R-t)\ge m+1>|R|+1$. Place the two matched vertices
first and last in an ordering of $I$, and put $R'=R$.

If $m=|R|$, both ends of $P$ lie in $R$. By toughness,
take $it\in E_G(I,T)$ and an end $q$ of $P$ with
$N_T(q)\setminus\{t\}\ne\emptyset$. Put $R'=R\setminus\{q\}$.
Prescribe $i$ first and $j\in N_I(q)\setminus\{i\}$ last.
If some $v\in I\setminus\{i\}$ has $|N_{R'}(v)|=1$, take $j=v$.
Such a vertex is unique, since $2(m-2)>m-1$, the maximum
number of nonedges between $I$ and $R'$.

Let $I=(i_1,\ldots,i_m)$ in the prescribed order and
$\mathcal J=\{1,\ldots,m-1\}$ be the gaps.
For $r\in R'$ put $A_r=\{j\in\mathcal J:ri_j,ri_{j+1}\in E(G)\}$.
Since $|N_I(r)|\ge m-1$, $|A_r|\ge m-3$. By construction,
$|N_{R'}(i_j)|\ge1$ for all $j$ and $|N_{R'}(i_j)|\ge2$ for
$2\le j\le m-1$. If $|I\setminus N(r)|=1$ for every $r\in R'$
and $|\bigcup_{r\in R'}(I\setminus N(r))|=2$, order $I$ so that
these two vertices are not consecutive; this is possible for $m\ge6$.

For $X\subseteq R'$, Hall's condition
$|\bigcup_{r\in X}A_r|\ge |X|$ holds if $|X|\le m-3$.
If $|X|=m-2$ violates it, all $r\in X$ miss the same interior
vertex of $I$, which then has at most one neighbor in $R'$.
If $|X|=m-1$ violates it, all $r\in R'$ miss one of two
consecutive vertices of $I$. Neither vertex is missed by all
of $R'$, contrary to the choice of the ordering. Hall's theorem yields $R'=\{r_1,\ldots,r_{m-1}\}$ with
$r_j\in N(i_j)\cap N(i_{j+1})$ for $1\le j<m$.
Use $i_1r_1i_2\ldots r_{m-1}i_m$ if $m=|R|+1$ and
$i_1r_1i_2\ldots r_{m-1}i_mq$ if $m=|R|$.
\end{proof}

\begin{proof}[Proof of Theorem~\ref{thm:new6tight}]
Let $T$ be a tight cut, $|T|=k\ge3$. For each component $C$ of
$G-T$, $|N_T(C)|\ge3$.

\smallskip
\noindent\textbf{Case 1.} $|T|=3$.
If exactly one component has order at least two, the result follows
from Lemma~\ref{lem:new6twoisolates}. Otherwise $\alpha(C)\le2$
for each component $C$. If at most one component is not a clique,
Lemma~\ref{lem:new6clique} gives the required bijection.

Suppose two components are not cliques. By $(P_2\cup4P_1)$-freeness,
the third is a singleton and the two noncliques are complete
multipartite with parts of size at most two.
If $|C|\ge5$, then by Lemma~\ref{lem:new6multi} every pair
of terminals is supported, since they have distinct neighbors
in $C$ by $3$-connectivity.
For $|C|=4$, $|N_C(X)|\ge |X|$ for $X\subseteq T$, since deleting
$(T\setminus X)\cup N_C(X)$ otherwise disconnects $G$. Match
the three terminals to three vertices. At least two of the three
pairs of matched vertices meet every part of size two, hence $C$
supports at least two pairs.

If $C\cong P_3$ has leaves $u,v$, then
$|N_T(u)|,|N_T(v)|\ge2$; it supports at least two pairs unless
$N_T(u)=N_T(v)$ has size two. Both components cannot support
only the same pair: deleting the pair and the two middle vertices
leaves at least five components, contradicting toughness. Assign distinct pairs to the noncliques and the remaining pair to the singleton.

\smallskip
\noindent\textbf{Case 2.} $|T|=4$.

If at least two components contain edges, all components
are cliques by $(P_2\cup4P_1)$-freeness. First suppose all four components are cliques.

For each component $C$, the graph $H_C$ on $T$ of its supported
pairs is a triangle with an isolated vertex, or $K_4-M_C$ for
a matching $M_C$. Indeed, $|N_T(C)|\ge3$, and two incident
terminals $s,t$ fail only if $N_C(s)=N_C(t)=\{w\}$.
Such a pair is impossible for $|N_T(C)|=3$ by the $2$-cut
argument of Lemma~\ref{lem:new6clique}; three terminals with
a common sole contact also give a $2$-cut.

Put $M=E(K_4)\setminus\bigcup_C E(H_C)$.
If two edges of $M$ share $a$, every $H_C$ isolates $a$,
contradicting toughness on $T-a$. Extend $M$ to a perfect matching
$M^*$. If three graphs $H_C$ omit a common perfect matching,
choose it as $M^*$ (it contains $M$). Set $D=K_4-M^*$.

Put $A_C=E(H_C)\cap E(D)$. Then $|A_C|\ge2$ and
$\bigcup_C A_C=E(D)$. If Hall's condition fails, three sets
$A_C$ consist of the same two edges. Adjacent edges imply
three triangles omitting the same terminal $t$, so
$c(G-(T-t))\ge4$. Opposite edges contradict the choice of $M^*$.

Suppose $G-T$ consists of three singletons and a nontrivial
$C$, which is complete multipartite by $(P_2\cup4P_1)$-freeness. For $t\in T$,
let $h_t$ be the number of singleton components not adjacent to
$t$. By $3$-connectivity and toughness,
$\sum_{t\in T}h_t\le3$ and $h_t\le2$. Thus at most one terminal
has $h_t=2$. We find a pair supported by $C$ containing it if it exists.

Let $L$ be a largest part of $C$, $Q=V(C)\setminus L$, $p=|L|$,
$q=|Q|$. Deleting $Q\cup T$ gives $p+3\le q+4$. If $p=q+1$, there is a $2$-matching between $T$ and $L$:
if all cross edges have a common end in $L$, or there are none,
$c(G-Q)\ge p>q$; if $t\in T$ covers them,
$c(G-Q-t)\ge p+1>q+1$. If $h_t=2$ and $N_L(t)=\emptyset$, then
$c(G-(Q\cup(T\setminus\{t\})))\ge p+3>q+3$.
Thus a matching of size two into $L$ can be chosen to saturate $t$
(replace one of its edges by an incident edge of $t$ if needed).
If all $h_t\le1$, take any such matching. Apply Lemma~\ref{lem:new6multi} to the two matched vertices in $L$.

For $p\le q$, choose $t$ with $h_t=2$ if it exists, and otherwise
any $t$ with $N_C(t)\ne\emptyset$. In the former case
$N_C(t)\ne\emptyset$ by toughness applied to $T\setminus\{t\}$.
We choose $a\in N_C(t)$ and $b\in N_C(t')$ for $t'\ne t$
with $a\ne b$. When $p=q$, each part $L'$ of size $p$ satisfies
$N_T(L')\ne\emptyset$ by toughness. If there is just one such
part and $N_{L'}(t)=\emptyset$, choose $b\in L'$. If
$N_{L'}(t)\ne\emptyset$, choose $a\in L'$; a distinct neighbor
$b$ of another terminal exists since $\{a,t\}$ is not a cut.
If there are two parts of size $p$, take $a,b$ in different parts:
if $t$ has neighbors in both, choose $b$ first, and otherwise
choose $a$ first. If $p<q$, any $a\in N_C(t)$ admits a distinct
$b$ by $3$-connectivity. The assertion follows from
Lemma~\ref{lem:new6multi}.

Let $\{x,y\}$ be the supported pair and assign the singletons to
the edges of $x,z,w,y$. If $h_t=2$, set $x=t$ and choose $z$
adjacent to the unique singleton seeing $t$. Assign it to $xz$,
and the other two to $zw,wy$. If all $h_t\le1$, each singleton supports an edge of $x,z,w,y$,
no two have the same unique supported edge (they would miss
the same internal terminal), and each edge is supported. Apply Hall's theorem.

\smallskip
\noindent\textbf{Case 3.} $|T|\ge5$.
All components are singletons by $(P_2\cup4P_1)$-freeness. Let $I=V(G)\setminus T$,
$|I|=|T|=k\ge9$, and let $H$ be the bipartite subgraph on $(I,T)$.
For $i\in I$, $d_H(i)\ge3$. For $t\in T$, $d_H(t)>0$ by toughness
on deleting $T-t$, and $d_H(t)\ge k-3$ by $(P_2\cup4P_1)$-freeness.

Add missing cross edges $it$ with $d_H(i)+d_H(t)\ge k+1$
iteratively. This preserves Hamiltonicity: if a Hamiltonian cycle
uses a new edge $i_1t_k$, its deletion gives the spanning path
$i_1,t_1,\ldots,i_k,t_k$. The degree sum implies
$\{j:i_1t_j\in E(H)\}\cap\{j:i_jt_k\in E(H)\}\ne\emptyset$.
For such $j$, replace $i_jt_j$ by $i_1t_j,i_jt_k$ to close a cycle.

Let $H'$ be the resulting bipartite graph. For $it\notin E(H')$,
$d_{H'}(i)+d_{H'}(t)\le k$, so $d_{H'}(i)=3$ and
$d_{H'}(t)=k-3$.
If $a,b$ count the nonuniversal vertices in $I,T$, respectively,
then $a(k-3)=3b\le3k$, whence $a\le4$. For $a>0$, $a\ge3$.
If $a=3$, their neighborhoods coincide and have size three
in the original graph as well, since $\delta(G)\ge3$. Deleting
the common neighborhood violates toughness. If $a=4$, then $3b=4(k-3)$, $k\ge9$ and $b\le k$ give
$k\in\{9,12\}$ and $k-b\le1$. Each nonuniversal terminal is adjacent to exactly one
of these four nonuniversal vertices in $I$. Each of the four
has at least two private terminal neighbors, giving four
disjoint paths of length two; unused terminals are singleton
paths. Alternate these $k-4$ paths with the $k-4$ universal
vertices of $I$ to obtain a Hamiltonian cycle. If $a=0$,
the closure is $K_{k,k}$. In either case $H$, hence $G$, is Hamiltonian.
\end{proof}

\subsection{Separations by three vertices}\label{sec:separations}

Suppose Theorem~\ref{main} is false. Choose a counterexample $G$
with $n$ minimum and, subject to this, $|E(G)|$ maximum. Suppose
$n\ge17$. By Theorem~\ref{thm:new6tight}, $G$ has no tight cut.
For every $3$-cut $T$, $G-T$ has precisely two components $A,B$,
with $N_T(A)=N_T(B)=T$. Call $(A,T,B)$ a nontrivial separation
if $|A|,|B|\ge2$. Then $\max\{\alpha(A),\alpha(B)\}\le3$.

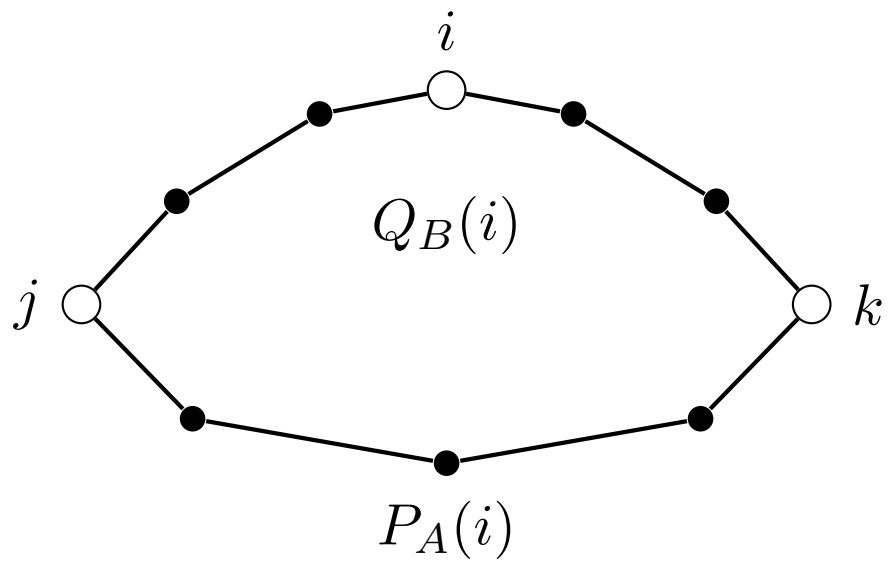
\begin{figure}[htbp]
\centering
\begin{tikzpicture}[scale=1.05,
  term/.style={circle,draw,fill=white,inner sep=2.5pt},
  dot/.style={circle,fill=black,inner sep=1.7pt}]
\node[term,label=left:$j$] (j) at (-2.3,0) {};
\node[term,label=right:$k$] (k) at (2.3,0) {};
\node[term,label=above:$i$] (i) at (0,1.35) {};
\foreach \x/\y/\v in {-1.6/-0.72/a1,0/-1/a2,1.6/-0.72/a3,
   -1.7/0.65/b1,-0.8/1.2/b2,0.8/1.2/b3,1.7/0.65/b4}
   \node[dot] (\v) at (\x,\y) {};
\draw[thick] (j)--(a1)--(a2)--(a3)--(k);
\draw[thick] (j)--(b1)--(b2)--(i)--(b3)--(b4)--(k);
\node at (0,-1.42) {$P_A(i)$};
\node at (0,0.50) {$Q_B(i)$};
\end{tikzpicture}
\caption{A Hamiltonian cycle $P_A(i)\cup Q_B(i)$.}
\label{fig:paths}
\end{figure}

For $T=\{i,j,k\}$, let $P_D(i)$ denote a $j$--$k$ path with interior
$D$ and $Q_D(i)$ one with interior $D\cup\{i\}$ using no edge of
$G[T]$. If both paths exist, $P_A(i)\cup Q_B(i)$ is a Hamiltonian cycle
of $G$ (Figure~\ref{fig:paths}).

\begin{lemma}\label{lem:smallshore}
Let $T$ be a $3$-cut of a $3$-connected graph $G$ with
$G-T$ consisting of two components $U,V$, where
$|U|,|V|\ge2$ and $\alpha(U)\le2$. Then $P_U(i)$ exists for some $i\in T$.

Suppose further that $|U|\ge3$ and $|U|$ is minimum over all
partitions $(U,T,V)$ of $V(G)$ with $|T|=3$, $|U|,|V|\ge2$
and $E_G(U,V)=\emptyset$ (not requiring $U,V$ to be connected).
Then $Q_U(i)$ exists for every $i\in T$. Moreover, if $G$ is
$(P_2\cup4P_1)$-free and $\alpha(V)\ge3$, then $P_U(i)$
exists for every $i\in T$.
\end{lemma}

\begin{proof}
The first assertion follows from Lemma~\ref{lem:new6clique}.
For a nonempty clique $R$, write $a,R,b$ for a path with ends
$a,b$ and interior $R$. If $N_R(a),N_R(b)\ne\emptyset$,
such a path exists unless $|R|\ge2$ and $N_R(a)=N_R(b)=\{x\}$.

Suppose $|U|\ge3$ is minimum. If $N_U(t)=\{u\}$ for $t\in T$,
$(U-u,(T-t)\cup\{u\},V\cup\{t\})$ contradicts minimality.
Thus $|N_U(t)|\ge2$ for every $t\in T$. Put
$H=G[U\cup T]-E(G[T])$. No single vertex $x\ne i$ separates $i$
from $\{j,k\}$ in $H$: for $x\in T$ use connectivity of $U$;
for $x\in U$, a component of $G[U-x]$ containing a surviving
neighbor of $i$ meets at least two terminals by $3$-connectivity.
By Menger's theorem, $H$ contains two paths from $i$ to $j,k$,
respectively, meeting only at $i$.

Take a longest $j$--$k$ path $P$ in $H$ containing $i$, oriented
from $j$ to $k$. Suppose $D$ is a component of $G[U-V(P)]$.
Put $X=N_P(D)$, $|X|\ge3$. By the argument in Lemma~\ref{lem:new6clique}, no two vertices
of $X$ are consecutive on $P$, and $X^+\cap U$ is independent
and anticomplete to $D$ (the added edge between successors
lies in $G[U]$ and the path through $D$ uses no edge of $G[T]$).
Hence $|X^+\cap U|\le1$ since $\alpha(U)\le2$.
The remaining attachments are $i^-$ and one of $k^-,k$;
both occur. Reversal shows that $i^+$ and one of $j,j^+$ occur.
Thus $|X|=3$. Minimality of $U$ gives $D=\{d\}$:
otherwise $D$ and its complement after deleting $X$ form
a smaller nontrivial separation.

Put $a=i^-$, $b=i^+$. By reversal and relabeling, the third
attachment $q$ follows $b$. Then $a=j^+$, $q\in\{k^-,k\}$.
Let $R$ be the nonempty list between $b,q$. Since $d$ is
anticomplete to $U\setminus\{d,a,b,q\}$, the latter induces a
clique. Any other component of $G[U-V(P)]$ must also have $b$ as an
attachment and be adjacent to the first vertex of $R$, contrary
to the nonconsecutiveness of its attachments. Hence $N_G(d)=\{a,b,q\}$ and $P$ is
$j,a,i,b,R,q$ if $q=k$, or $j,a,i,b,R,q,k$ otherwise.
In the following paths ending at $q$, append $k$ when $q\ne k$.

If $q\ne k$ and $q,R,k$ exists, use $j,a,i,b,d,q,R,k$.
Thus either $q=k$, $N_R(k)=\emptyset$, or
$N_R(q)=N_R(k)=\{x\}$ with $|R|\ge2$.
We consider the three cases in Table~\ref{tab:smallshorepaths}.

\begin{table}[htbp]
\centering
\caption{Paths through $d$ (append $k$ if the last vertex is $q\ne k$).}
\label{tab:smallshorepaths}
\small
\begin{tabular}{cll}
\toprule
Case & Condition & Paths \\
\midrule
(I) & $N_R(i)\ne\emptyset$ &
$(j,a,i,R,b,d,q)$; $(j,a,d,b,i,R,q)$ \\
(II) & $N_R(i)=\emptyset,\ N_R(j)\ne\emptyset$ &
$(j,R,b,i,a,d,q)$; $(j,R,a,i,b,d,q)$ \\
(III) & $N_R(i)=N_R(j)=\emptyset$ &
$(j,q,d,a,i,b,R,k)$; $(j,a,i,q,d,b,R,k)$ \\
\bottomrule
\end{tabular}
\end{table}

\noindent\textbf{Case (I).} If neither path exists, then
$N_R(i)=N_R(b)=N_R(q)=\{x\}$ and $|R|\ge2$.
If $N_R(j)\setminus\{x\}\ne\emptyset$, use
$j,R,b,i,a,d,q$. Otherwise $\{x,a\}$ separates $R-\{x\}$
(if $q\ne k$, then $N_R(k)\subseteq\{x\}$).

\noindent\textbf{Case (II).} Failure of both paths gives
$N_R(j)=N_R(b)=\{y\}$, $N_R(a)\subseteq\{y\}$, $|R|\ge2$.
For $q=k$ or $N_R(k)=\emptyset$, $\{y,q\}$ separates $R-\{y\}$.
Otherwise $N_R(q)=N_R(k)=\{x\}$. Connectivity of $G-y$
gives $x\ne y$, and connectivity of $G-\{x,y\}$ gives
$R=\{x,y\}$. Use $j,y,b,i,a,d,q,x,k$.

\noindent\textbf{Case (III).} If $q=k$ or $N_R(k)=\emptyset$, the cut
$\{a,b,q\}$ separates $R\cup\{d\}$, a smaller side.
Otherwise $N_R(q)=N_R(k)=\{x\}$, $|R|\ge2$.
We have $N_R(a)\setminus\{x\},N_R(b)\setminus\{x\}\ne\emptyset$
since neither $\{x,a\}$ nor $\{x,b\}$ is a cut. If $jq\in E(G)$ or $iq\in E(G)$,
use the respective path in Table~\ref{tab:smallshorepaths}.
Otherwise $\{a,b,k\}$ separates $R\cup\{d,q\}$, contrary to minimality. Hence $Q_U(i)$ exists.

Suppose $\alpha(V)\ge3$. Then $G[U]$ is complete multipartite
with parts of size at most two. Recall $|N_U(t)|\ge2$ for $t\in T$.
For $|U|\ge5$, any two distinct vertices are the ends of a spanning
path of $G[U]$ by Lemma~\ref{lem:new6multi}.
For $|U|=3$ and $G[U]=P_3$, each terminal is adjacent to a leaf
and each leaf is adjacent to at least two terminals, so distinct
leaf neighbors exist for any terminal pair.
For $|U|=4$, each part $L$ of size two has $|N_T(L)|\ge2$:
otherwise $(U\setminus L)\cup N_T(L)$ contradicts $3$-connectivity
or minimality of $|U|$. For any terminal pair choose distinct
neighbors in $U$ meeting each two-vertex part. If there is one such part, choose a neighbor in it first; if
there are two, choose neighbors in different parts, possible since
each terminal has at least two neighbors and the pair meets both parts. Lemma~\ref{lem:new6multi} yields all $P_U(i)$.
\end{proof}

\paragraph*{Contraction of one side.}

Let $(A,T,B)$ be a nontrivial separation with $T=\{i,j,k\}$.
Contract $A$ to a vertex $z$ with $N_H(z)=T$. Put
$T_A=\{t\in T:N_A(t)=A\}$. We consider the three graphs $H$
with $H[T]=G[T]$, $K_3$ and $G[T]+E(K_{T_A})$, respectively.

Each $H$ is $(P_2\cup4P_1)$-free. Suppose $H$ contains an induced
copy $J$ of $P_2\cup4P_1$ with edge $xy$. If $xy=ij$ is a new
edge in $T$, then $k\in V(J)$ since $\alpha(B)\le3$ and
$zi,zj\in E(H)$. Hence $H[T]\ne K_3$ and $i,j\in T_A$, $k\notin T_A$.
For $a\in A\setminus N_A(k)$, replacing $j$ by $a$ gives an induced
$P_2\cup4P_1$ in $G$. If $z\in\{x,y\}$, then $\alpha(B)\ge4$.
If $z\in V(J)\setminus\{x,y\}$, replace $z$ by any vertex in $A$.
Otherwise $J$ is induced in $G$. Each case is a contradiction.

For $3$-connectivity it suffices that
\begin{equation}\label{eq:contract}
|N_B(t)|=1\ \Longrightarrow\ N_{H[T]}(t)\ne\emptyset
\quad(t\in T).
\end{equation}
If $|X|\le2$ and $H-X$ is disconnected, then $z\in X$ since
$G$ is $3$-connected, and $X=\{z,x\}$ with $x\in B$ since $N_T(B)=T$.
For each component $D$ of $B-x$, $|N_T(D)|\ge2$. Hence these
neighborhoods intersect pairwise; by \eqref{eq:contract}, each
terminal outside their union has a neighbor in $T$.
Thus $H-X$ is connected.

Assume \eqref{eq:contract}. It suffices to check cuts of $H$
containing $z$, say $\{z\}\cup X$ with $|X|\ge2$.
Since adding back $A$ to $G-A-X$ merges at most three components,
$c(H-z-X)\le c(G-A-X)\le c(G-X)+2\le|X|+1$,
where the last inequality holds since $G$ has no tight cut.
Thus $H$ is $1$-tough.

Suppose three vertices of degree three induce a triangle $A$. Its external
neighbors $T$ are distinct by $3$-connectivity, and $G-(A\cup T)$
is connected by absence of tight cuts. Contract $A$ retaining
$G[T]$. Since $|N_A(t)|=1$ for each $t\in T$, condition
\eqref{eq:contract} follows from $\delta(G)\ge3$.
By minimality, $H$ is Hamiltonian since $|V(H)|=n-2>12$.
Replace its passage through $z$ by a path spanning $A$,
a contradiction.

For $A=\{x,y\}$, complete $T_A$ to a clique in $H$.
We have $|N_T(x)|,|N_T(y)|\ge2$.
If $|N_B(t)|=1$ and $N_{G[T]}(t)=\emptyset$, then $N_A(t)=A$.
If $T_A=\{t\}$, $x,y,t$ form the excluded triangle of cubic
vertices. Thus \eqref{eq:contract} holds and the smaller $H$
($n-1>12$) is Hamiltonian.
Let $C$ be a Hamiltonian cycle of $H$. Table~\ref{tab:lift-small}
gives a Hamiltonian cycle of $G$ by replacing the indicated subpath
of $C$ (relabel vertices if necessary). In the first case the two
terminals have distinct neighbors in $A$ because
$|N_T(x)|,|N_T(y)|\ge2$. In the second case $i,j\in T_A$;
choose $y\in N_A(k)$. The new edges of $C$ cannot join the two
neighbors of $z$ (forming a triangle) or contain two edges
(forming a $4$-cycle unless there is already a triangle).

\begin{table}[htbp]
\centering
\caption{Replacement of subpaths of $C$ for $A=\{x,y\}$.}
\label{tab:lift-small}
\begin{tabular}{lll}
\toprule
Condition & Subpath of $C$ & Subpath in $G$ \\
\midrule
$E(C)\cap(E(H[T])\setminus E(G[T]))=\emptyset$
 & $izj$ & $ixyj$ \\
$ij\in E(C)\cap(E(H[T])\setminus E(G[T]))$ & $jizk$ & $jxiyk$ \\
\bottomrule
\end{tabular}
\end{table}

\paragraph*{A complete multipartite side.}
Suppose now that $B$ is complete multipartite of order $m\ge7$
with each part of size at most three. By $3$-connectivity, $|N_B(X)|\ge|X|$ for $X\subseteq T$;
otherwise $(T\setminus X)\cup N_B(X)$ is a cut of size at most two.
Hall's theorem gives a matching saturating $T$, and
Lemma~\ref{lem:new6multi} gives all $P_B(i)$. We show that
$Q_B(i)$ exists if $|N_B(i)|\ge2$.

Choose distinct $u,v\in N_B(i)$, and distinct $x\in N_B(j)$,
$y\in N_B(k)$. If $m=7$, require that every part of size three
contains a chosen vertex. Each such part $L$ satisfies
$N_T(L)\ne\emptyset$; otherwise $c(G-(V(B)\setminus L))\ge4$
contradicts toughness or the absence of a tight cut. Choose $u,v$
meeting each such part $L$ with $i\in N_T(L)$. Since
$|N_B(i)|\ge2$, at most one such part is not met; choose $x,y$
to meet it. Any vertex of $N_B(j)\cup N_B(k)$ belongs to some
pair of distinct representatives of $N_B(j),N_B(k)$. If $\{u,v\}=\{x,y\}$, change one vertex to a neighbor of a terminal
outside $\{u,v\}$, which exists by Hall's condition. Both $u,v$ remain
among the chosen vertices.

Add two auxiliary vertices with neighborhoods $\{u,v\}$ and
$\{x,y\}$ respectively to $B$. For $m\ge8$ any two nonadjacent
old vertices have degree sum at least $2(m-3)\ge m+2$.
For $m=7$, in a part of size three a chosen vertex has degree at
least five and the others at least four. Add the missing edges at
that vertex first, then the last edge of the part. Smaller parts
have minimum degree at least five in the auxiliary graph.
Thus Lemma~\ref{lem:closure} allows us to complete $B$ to a
clique. The prescribed two-edge paths through the auxiliary vertices
form one path or two disjoint paths since $\{u,v\}\ne\{x,y\}$.
They can be extended to a Hamiltonian cycle in the completed
graph. By Lemma~\ref{lem:closure}, the auxiliary graph has a
Hamiltonian cycle. The auxiliary vertices have degree two.
Deleting the second one and replacing the first by $i$, then
adding $jx$ and $ky$, gives $Q_B(i)$.

Replace $B$ by a clique $W$ of order $m-1$, where each terminal
$t$ with $|N_B(t)|=1$ has a unique neighbor in $W$ (distinct for
different such $t$) and the other terminals are complete to $W$.
Write $H$ for the result. Let $X$ be a cut of $H$ with $W\not\subseteq X$.
Let $Y\subseteq V(G)$ consist of $X\setminus W$ and the unique
neighbors in $B$ of the terminals $t\in T\setminus X$ with
$N_W(t)\subseteq X$. Since the singleton neighborhoods in $W$ are
distinct, $|Y|\le|X|$ and $|V(B)\setminus Y|\ge m-3\ge4$.
Thus $B-Y$ is connected. Contracting $B-Y$ in $G-Y$ and
$W-X$ in $H-X$ gives two graphs, the former a spanning
subgraph of the latter. Hence
$c(H-X)\le c(G-Y)\le|Y|\le|X|$ and $|X|\ge|Y|\ge3$.
For $W\subseteq X$, $c(H-X)\le\alpha(A)+3\le6\le|W|\le|X|$.
Hence $\kappa(H)\ge3$ and $\tau(H)\ge1$.

Suppose $J$ is an induced $P_2\cup4P_1$ in $H$ meeting $W$.
If $V(J)\cap W$ consists of one isolated vertex, then
$|N_B(t)|=1$ for $t\in T\cap V(J)$. Replace this vertex by one
in $B\setminus N_B(T\cap V(J))$. If the edge of $J$ lies in $W$,
choose an edge in the same set, which has at least four vertices.
If the edge joins $t\in T$ to $W$, use the matched neighbor of
$t$ in $B$; it differs from the unique neighbors of the other
terminals in $J$. In each case $G$ contains an induced
$P_2\cup4P_1$, a contradiction. Thus $H$ is $(P_2\cup4P_1)$-free and $|V(H)|=n-1>12$.
By minimality, $H$ has a Hamiltonian cycle.
The three subpaths between consecutive terminals have interiors
in $A$, in $W$ or empty. If exactly one subpath meets $W$, replace
it by $P_B(i)$ for the omitted terminal $i$. Otherwise two subpaths
meet $W$ and their common terminal $i$ satisfies $|N_B(i)|\ge2$;
replace their union by $Q_B(i)$. In either case $G$ is Hamiltonian,
a contradiction.

\paragraph*{Nontrivial separations.}
Choose a nontrivial separation $(A,T,B)$ with $|A|$ minimum.
Then $|A|\ge3$ and $|B|\ge(n-3)/2\ge7$. As $G$ has no tight cut, the minimality condition in
Lemma~\ref{lem:smallshore} holds. If $\alpha(A)=3$, then $B$
is complete multipartite with parts of size at most three,
already excluded. Hence $\alpha(A)\le2$.

If $\alpha(B)\le2$, Lemma~\ref{lem:smallshore} gives $P_B(i)$
for some $i$ and $Q_A(i)$; their union is Hamiltonian.
If $\alpha(B)=3$, every $P_A(i),Q_A(i)$ exists. Contract $A$
to $z$ and complete $T$. The resulting $H$ satisfies
\eqref{eq:contract}, is $1$-tough and $(P_2\cup4P_1)$-free, and contains $K_4$,
so it is neither cubic exception. By minimality it is Hamiltonian.
Let $C$ be a Hamiltonian cycle of $H$. If both subpaths between
consecutive terminals other than the path through $z$ meet $B$,
replace the path through $z$ by $P_A(i)$ for the remaining terminal
$i$. Otherwise replace the union of the path through $z$ and an
edge of $T$ on $C$ by $Q_A(i)$ for their common terminal $i$.
Then $G$ is Hamiltonian, a contradiction. Hence every $3$-cut
isolates a vertex.

\section{A bound on \texorpdfstring{$n$}{n}}\label{sec:order}

Let $O(G)=\{v\in V(G):G-v\text{ is Hamiltonian}\}$.
A vertex of degree three is called a cubic vertex.

\subsection{Degrees of vertices in \texorpdfstring{$O(G)$}{O(G)}}

We use the argument of Sanka~\cite[Theorem~3]{Sanka} with some modifications.

\begin{lemma}\label{lem:omittable-degree}
Let $G$ be a non-Hamiltonian $1$-tough $(P_2\cup4P_1)$-free graph
with $n\ge17$. Then $d_G(v)\le4$ for every $v\in O(G)$.
If $\alpha(G)\le6$, then $d_G(v)\le3$ for every $v\in O(G)$.
\end{lemma}

\begin{proof}
Let $h\in O(G)$ with $d:=d_G(h)=\max\{d_G(v):v\in O(G)\}\ge4$.
Orient a Hamiltonian cycle $C$ of $G-h$.
For $z\in V(C)$, let $z^+,z^-$ denote its successor and predecessor.
For $p,q\in V(C)$, let $p\overrightarrow C q$ and
$p\overleftarrow C q$ denote the $(p,q)$-paths on $C$ in the two
directions (each is a single vertex if $p=q$).

List $N(h)=\{v_1,\ldots,v_d\}$ cyclically and put
$u_i=v_i^+$, $U=\{u_1,\ldots,u_d\}$ and $I_0=U\cup\{h\}$.
No two vertices of $N(h)$ are consecutive on $C$. For $i\ne j$,
$u_i u_j\in E(G)$ gives the Hamiltonian cycle
$h v_i\overleftarrow C u_j\,u_i\overrightarrow C v_j h$.
Thus $I_0$ is independent and for every $z\in N(I_0)$,
$|N_{I_0}(z)|\ge d-2$ by $(P_2\cup4P_1)$-freeness.

For each $i$, $|N_{I_0}(u_i^+)|\ge d-2\ge2$.
If $u_i^+h\in E(G)$, replace $v_i u_i u_i^+$ on $C$ by
$v_i h u_i^+$. Otherwise $u_i^+u_j\in E(G)$ for some $j\ne i$,
and $h v_j\overleftarrow C u_i^+\,u_j\overrightarrow C v_i h$
is a Hamiltonian cycle of $G-u_i$. Thus $I_0\subseteq O(G)$ and
$d_G(v)\le d$ for $v\in I_0$.

Since $d\ge4$, $V(G)\setminus N(U)$ is independent by $(P_2\cup4P_1)$-freeness.
It contains $I_0$, so $|N(U)|\ge n/2$ by toughness. Thus some
edge $xx^+$ of $C$ lies in $G[N(U)]$. Then $xh\notin E(G)$
(otherwise $x^+\in U$). Renumber cyclically so that $x$ lies
strictly between $u_d$ and $v_1$ and put
$\ell=\min\{i:xu_i\in E(G)\}$ and
$r=\max\{i:x^+u_i\in E(G)\}$. Since
$|N_U(x)|\ge d-2$ and $|N_U(x^+)|\ge d-3$, we get
$\ell\le3$ and $r\ge d-3$. Table~\ref{tab:exchanges} gives $r\le\ell\le3<d$ and, for
$w=u_\ell^+$, $wh\notin E(G)$ and $N_U(w)\subseteq\{u_r,\ldots,u_\ell\}$.

\begin{table}[htbp]
\centering
\caption{Hamiltonian cycles arising from the indicated conditions.}
\label{tab:exchanges}
\small
\begin{tabular}{ll}
\toprule
Condition & Hamiltonian cycle \\
\midrule
$\ell<r$ & $x u_\ell\overrightarrow C v_r h v_\ell
\overleftarrow C x^+\,u_r\overrightarrow C x$ \\
$wh\in E(G)$ & $h v_r\overleftarrow C x^+\,u_r
\overrightarrow C u_\ell\,x\overleftarrow C w h$ \\
$wu_j\in E(G),\ j<r$ & $h v_j\overleftarrow C x^+\,u_r
\overrightarrow C u_\ell\,x\overleftarrow C w\,u_j
\overrightarrow C v_r h$ \\
$wu_j\in E(G),\ j>\ell$ & $h v_r\overleftarrow C x^+\,u_r
\overrightarrow C u_\ell\,x\overleftarrow C u_j\,w
\overrightarrow C v_j h$ \\
\bottomrule
\end{tabular}
\end{table}

As $wu_\ell\in E(G)$ and $wh\notin E(G)$,
$d-2\le |N_U(w)|\le\ell-r+1\le 7-d$. Hence $d\le4$.

For $d=4$, $2|N(I_0)|\le\sum_{v\in I_0}d_G(v)\le20$.
Since $V(G)\setminus N(I_0)$ is independent,
$n\le10+\alpha(G)\le16$ if $\alpha(G)\le6$, a contradiction.
\end{proof}

\subsection{Independence number at most five}

A non-Hamiltonian graph is \emph{maximal non-Hamiltonian} if
the addition of any missing edge makes it Hamiltonian.

\begin{theorem}\label{thm:cubic-domination}
Let $G$ be a $1$-tough $3$-connected $(P_2\cup4P_1)$-free maximal
non-Hamiltonian graph with $\alpha(G)\le5$. If each vertex of degree
at least four has a cubic neighbor, then $n\le16$.
\end{theorem}

\begin{proof}
Suppose $n\ge17$ and put $B=G[\{v:d_G(v)=3\}]$.
For each independent set $I$ of size five, $|N_I(x)|\ge2$ for
$x\notin I$. By Lemma~\ref{lem:omittable-degree},
$O(G)\subseteq V(B)$.

Let $N(v)=\{a,b,c\}$ for a cubic vertex $v$.
If $a\in O(G)$, every Hamiltonian cycle of $G-a$ contains $bvc$,
so $N(a)\cap\{b,c\}=\emptyset$ (otherwise $a$ can be inserted).
If $ab\notin E(G)$, a Hamiltonian cycle of $G+ab$ contains $ab$
and exactly one of $va,vb$. It contains $bavc$ or $abvc$ (possibly
in reverse order). Replacing that path by $bvc$ or $avc$,
respectively, gives $a\in O(G)$ or $b\in O(G)$. Thus
$G[N(v)\setminus O(G)]$ is complete.

If $v$ is isolated in $B$, $G[N(v)]\cong K_3$. If $uv$ is a
component of $B$, then $G[N(u)\setminus\{v\}]\cong K_2$ and
$G[N(v)\setminus\{u\}]\cong K_2$. If $v\notin O(G)$, then
$G[N[u]]\cong K_4$ with $u,v$ cubic, contradicting $3$-connectivity.
Similarly $u\in O(G)$, so $N(u)\cap N(v)=\emptyset$.
If $K_3$ is a component of $B$, none of its vertices lies in $O(G)$,
and each has three neighbors outside $O(G)$, giving again a $K_4$
with at least two cubic vertices. Also $K_4$ cannot be a component
of $B$ since $G$ is connected and $n\ge17$.

If $\alpha(B)\ge5$, an independent $5$-set in $B$ gives
$2(n-5)\le15$, impossible. If $I$ is an independent $4$-set in $B$,
then $|V(G)\setminus N[I]|\le1$. Thus
$17\le n\le4+|N(I)|+1\le17$, so $n=17$ and
$N(u)\cap N(v)=\emptyset$ for distinct $u,v\in I$.

Suppose $\alpha(B)=4$ and some component is noncomplete.
Choose a maximum independent set $I$ of $B$ and two vertices
$u,v\in I$ in the same component with $d_B(u,v)$ minimum over
all such pairs and sets. Then $d_B(u,v)\ge3$. Replacing $u$ by
its neighbor on a shortest $(u,v)$-path preserves independence
and decreases the distance, a contradiction. Thus $B=tK_1\cup kK_2$ with $t+k=4$.
Any two vertices from distinct components extend to an independent
$4$-set, so have no common neighbor; the same holds for the two ends of each isolated edge.
Since every vertex outside $B$ has a neighbor in $B$,
$n=(t+2k)+(3t+4k)=4t+6k\ne17$. Thus $\alpha(B)\le3$.

By hypothesis $B\ne\emptyset$. If $B=G$, then
$n\le4\alpha(B)\le12$, a contradiction. As $G$ is connected and $B\ne G$, $B$ is $2$-degenerate.
Hence $\chi(B)\le3$.

For a component $U$ of $B$, put $b_U=|V(U)|$ and $e_U=|E(U)|$.
Then
\begin{equation}\label{eq:degreecount}
n\le |V(B)|+e_G(V(B),V(G)\setminus V(B))
=\sum_U(4b_U-2e_U).
\end{equation}
Writing $b=b_U$, $e=e_U$, we have $b\le3\alpha(U)$ and $e\ge b-1$.
If $e=b-1$, $\alpha(U)\ge\lceil b/2\rceil$; if $e=b$,
$\alpha(U)\ge\lceil(b-1)/2\rceil$ since deleting a vertex of its
unique cycle leaves a forest. Table~\ref{tab:cubic} follows.

\begin{table}[htbp]
\centering
\caption{Bounds on $4b-2e$ for a component $U$ of $B$.}
\label{tab:cubic}
\begin{tabular}{llcc}
\toprule
Case & $b=|V(U)|$ & Lower bound on $e=|E(U)|$ & $4b-2e\le$ \\
\midrule
$B$ connected & $b\le7$ & $b-1$ & $16$ \\
 & $b=8$ & $8$ & $16$ \\
 & $b=9$ & $10$ & $16$ \\
$B$ disconnected, & $b\le4$ & $b-1$ & $10$ \\
$U$ not complete & $b=5$ & $5$ & $10$ \\
 & $b=6$ & $7$ & $10$ \\
\bottomrule
\end{tabular}
\end{table}

By \eqref{eq:degreecount} and Table~\ref{tab:cubic}, if $B$
is connected then $n\le16$; if $B$ is disconnected and has a
noncomplete component $U$, then $\alpha(U)=2$ and the other
component is complete, so $n\le10+6=16$. Otherwise
$B=tK_1\cup kK_2$ with $t+k\le3$ and $17\le n\le4t+6k$,
whence $B=3K_2$.

Let $B=3K_2$, $E(B)=\{u_iv_i:1\le i\le3\}$ and
$W=V(G)\setminus V(B)$. Since $\sum_{w\in W}|N_B(w)|=12$,
$|W|\ge11$ and $|N_B(w)|\ge1$, the possibilities are
\begin{equation}\label{eq:cubic-neighbors}
\begin{aligned}
 n=18 &: \quad |N_B(w)|=1\quad (w\in W);\\
 n=17 &: \quad |N_B(y)|=2,\quad |N_B(w)|=1\quad
 (w\in W\setminus\{y\}).
\end{aligned}
\end{equation}
If $n=17$, the neighbors of $y$ in $B$ lie on distinct edges,
say $u_1v_1,u_2v_2$.

For an independent set $I$ of size five, $|I\cap\{u_i,v_i\}|=1$
for each $i$: otherwise $N_W(u_i)\subseteq I$ since $|N_I(u_i)|\ge2$,
contrary to $G[N_W(u_i)]\cong K_2$. The three vertices of
$V(B)\setminus I$ each have a neighbor in $I\cap W$, so
$\max_{w\in I\cap W}|N_B(w)|\ge2$.

For $w\in W$ with $|N_B(w)|=1$, define its index to be $i$
if $N_B(w)\subseteq\{u_i,v_i\}$. Vertices of distinct indices
are adjacent; otherwise they and three cubic vertices avoiding
their neighbors form an independent $5$-set, a contradiction.

For each edge write $N_W(u_i)=\{a_i,b_i\}$ and
$N_W(v_i)=\{c_i,d_i\}$. If $y$ exists, label its occurrences
as $b_1=b_2=y$ by relabeling the two cubic edges.
Let $P_i=a_ib_iu_iv_ic_id_i$ for $1\le i\le3$ if $n=18$.
If $n=17$, omit $b_2=y$ in $P_2$. The three paths are disjoint
and cover $V(G)$. Their ends have exactly one neighbor in $B$.
Hence $d_1a_2,d_2a_3,d_3a_1\in E(G)$, and $G$ is Hamiltonian.
\end{proof}

\subsection{Independence number six}\label{sec:six-no-cuts}

\begin{theorem}\label{thm:six-no-cuts}
Let $G$ be a $1$-tough $3$-connected $(P_2\cup4P_1)$-free graph
with $n\ge17$ and $\alpha(G)=6$. If every vertex of degree at least
four has a cubic neighbor, $G$ has no tight cut, and every $3$-cut
isolates a vertex, then $G$ is Hamiltonian.
\end{theorem}

\begin{proof}
There is no partition $(A,T,B)$ with $|T|=3$, $|A|,|B|\ge2$
and $E_G(A,B)=\emptyset$.

Let $I$ be a maximum independent set, $S=V(G)\setminus I$,
$s=|S|\ge11$. Let $L,D$ be the cubic vertices in $I,S$,
respectively, and $b=|L|$, $d=|D|$. By $(P_2\cup4P_1)$-freeness,
$|N_I(x)|\ge3$ for every $x\in S$. Thus $N(D)\subseteq I$.
Since $s>6$, $G[S]$ contains an edge and $d\le3$ by $(P_2\cup4P_1)$-freeness.
Every vertex of $S\setminus D$ has a neighbor in $L$. Thus
$11\le s\le d+3b-e_G(D,L)$, so $b\ge3$.
If $b=3$, then $d-e_G(D,L)\ge2$, and at least two vertices of $D$
have neighborhood $I\setminus L$, contradicting the cut condition.
If $b\ge5$, $|N_L(x)|\ge b-3$ for all $x\in S$ gives
$11(b-3)\le3b$, impossible. Thus $b=4$ for every maximum
independent set.

Write $L=\{l_1,l_2,l_3,l_4\}$ and $I\setminus L=\{a,b'\}$.
Then $|N_L(x)|\ge1$ for $x\in S$, $\sum_{x\in S}|N_L(x)|=12$,
so $s\in\{11,12\}$. Put $U_i=\{x\in S:N_L(x)=\{l_i\}\}$.
For $s=11$ there is a unique $z$ with $N_L(z)=\{l_1,l_2\}$,
after relabeling. See Figure~\ref{fig:incidence}. Since $|N_I(x)|\ge3$ for $x\in S$,
$\{a,b'\}\subseteq N(x)$ for $x\in\bigcup_i U_i$ and
$N_{\{a,b'\}}(z)\ne\emptyset$ if $s=11$.

\begin{figure}[htbp]
\centering
\begin{tikzpicture}[scale=.88,
 lvertex/.style={circle,draw,inner sep=1.5pt,minimum size=6mm,font=\small},
 group/.style={draw,rounded corners,minimum width=1.06cm,minimum height=7mm,inner sep=2pt,font=\small}]
\foreach \shift/\case in {0/12,6.7/11}{
  \begin{scope}[xshift=\shift cm]
    \foreach \i in {1,2,3,4}{
       \node[lvertex] (l\i) at ({1.35*(\i-1)},1.45) {$l_\i$};
       \ifnum\case=11\relax
         \ifnum\i<3 \def\num{2}\else\def\num{3}\fi
       \else\def\num{3}\fi
       \node[group] (u\i) at ({1.35*(\i-1)},0) {$U_\i:\num$};
       \draw (l\i)--(u\i);
    }
    \ifnum\case=11\relax
       \node[circle,draw,inner sep=1pt,font=\small] (z) at (.675,2.3) {$z$};
       \draw (l1)--(z)--(l2);
    \fi
    \node at (2.025,-.83) {$s=\case$};
  \end{scope}
}
\end{tikzpicture}
\caption{Edges between $L$ and $S$, with $|U_i|$ indicated.}
\label{fig:incidence}
\end{figure}
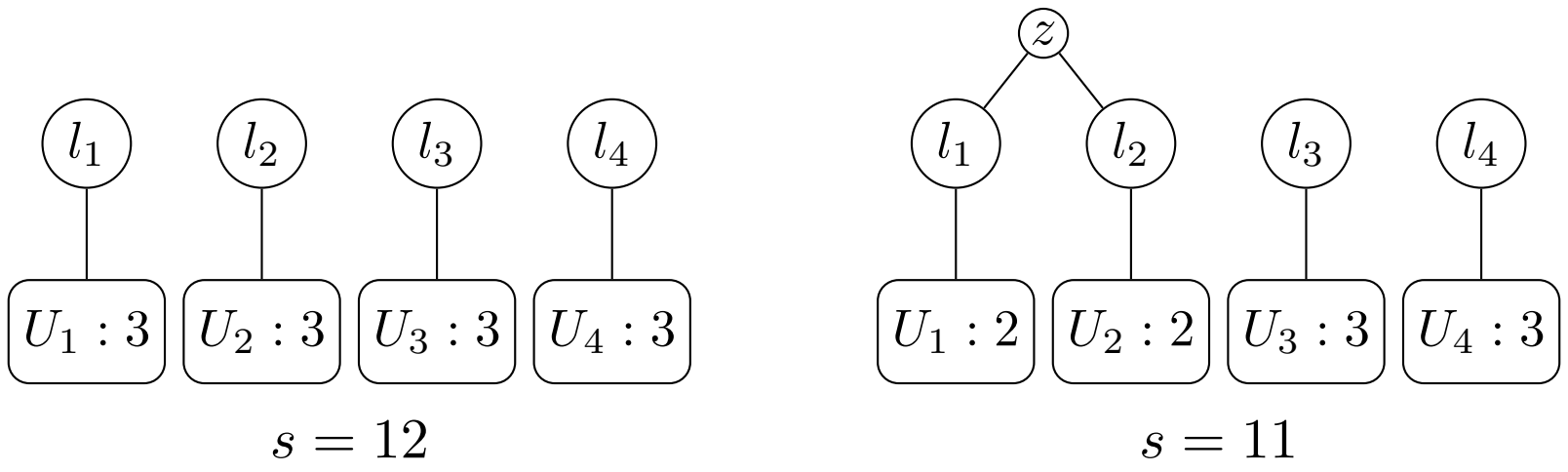

It suffices to find two disjoint paths covering $G-\{a,b'\}$
with ends in $S$, neither equal to the singleton $z$.
The paths and $a,b'$ then form a Hamiltonian cycle (if $z$ is
an end, join it to a neighbor in $\{a,b'\}$).

\medskip
\noindent\textbf{The sets $U_i$ of order three.}
Let $|U_i|=3$. Since $G[U_i]\not\cong P_2\cup P_1$ (otherwise
$U_i\cup(L\setminus\{l_i\})$ induces $P_2\cup4P_1$),
$G[U_i]$ is isomorphic to $3K_1$, $P_3$ or $K_3$. In the latter
two cases $R_i=U_i\cup\{l_i\}$ has a spanning path between any
distinct $x,y\in U_i$: writing $z'$ for the third vertex,
use $(x,z',l_i,y)$ or $(x,l_i,z',y)$.

If $U_i$ is independent, $I'=U_i\cup(L\setminus\{l_i\})$
is maximum, so $U_i=\{u,w,w'\}$ with $d_G(u)=3$ and
$d_G(w),d_G(w')\ge4$. No vertex of $S\setminus U_i$ is cubic:
all its neighbors would lie in $I'$, but it has a neighbor in
$\{a,b'\}$.
Thus at most one triple $U_i$ is independent.
For $x\in U_j$, $j\ne i$, its only cubic neighbor in $I'$ is
$l_j$ (in particular $u$ has all neighbors in $I$). Since
$|N_{I'}(x)|\ge3$, $xw,xw'\in E(G)$.

\medskip
\noindent\textbf{The case $s=12$.}
For independent $U_i$, let $P_1,P_2,P_3$ be spanning paths of
the three other $R_j$. With the paths oriented arbitrarily, $u,l_i,w,P_1$ and $P_2,w',P_3$
cover $G-\{a,b'\}$, with ends in $S$.

Otherwise each $R_i$ permits arbitrary distinct ends in $U_i$.
Contract all $R_i$ in $G-\{a,b'\}$, suppressing parallel edges.
The connected quotient has a $2$-matching or is $K_{1,3}$.
If the quotient is $K_{1,3}$, some two edges to distinct leaves
have distinct ends in the center; otherwise the common central
vertex together with $a,b'$ is a forbidden $3$-cut. We can thus
join four spanning paths of the $R_i$ using two disjoint edges
to obtain two paths.

\medskip
\noindent\textbf{The case $s=11$.}
Put $Q=\{l_1,l_2,z\}\cup U_1\cup U_2$.
If $U_1\cup U_2$ is independent, $I'=U_1\cup U_2\cup\{l_3,l_4\}$
is maximum, with exactly two cubic vertices in $U_1\cup U_2$.
Both $a,b'$ are adjacent to them, contrary to the uniqueness
of a vertex outside $I'$ with two cubic neighbors in $I'$.

Write $U_1=\{r,s_1\}$ and $U_2=\{t,s_2\}$, relabeling so that
$rs_1$ or $rt$ is an edge. Table~\ref{tab:qcover} gives two disjoint paths covering $Q$.
In the first column of paths the ends include any one vertex
of $U_1$ and both of $U_2$ if $rs_1\in E(G)$, or all four vertices
if $rt\in E(G)$. In the second column the ends can include $z$
and any vertex of $U_1\cup U_2$ by relabeling.

\begin{table}[htbp]
\centering
\caption{Two-path covers of $Q$. Each ordered tuple denotes a path.}
\label{tab:qcover}
\small
\begin{tabular}{lll}
\toprule
Edge & Ends in $U_1\cup U_2$ & One end $z$ \\
\midrule
$rs_1$ & $(r,s_1,l_1,z,l_2,t),\ (s_2)$
       & $(z,l_1,r,s_1),\ (t,l_2,s_2)$ \\
$rt$ & $(r,t),\ (s_1,l_1,z,l_2,s_2)$
     & $(z,l_1,s_1),\ (r,t,l_2,s_2)$ \\
\bottomrule
\end{tabular}
\end{table}

If $U_i$ ($i\in\{3,4\}$) is independent, let $P_1,P_2$ be
the paths covering $Q$ with ends in $U_1\cup U_2$, and $P_3$
a spanning path of the other $R_j$. Again $u,l_i,w,P_1$ and
$P_2,w',P_3$ give the required cover.

Suppose $R_3,R_4$ both permit arbitrary distinct ends in
$U_3,U_4$. Put $H=G-\{a,b'\}$. All edges between
$Q,R_3,R_4$ have ends in $S$, and the cut hypotheses give
$|N_H(R_j)|\ge2$ and $|N_H(R_j^c)\cap R_j|\ge2$ for $j=3,4$,
where $R_j^c=V(H)\setminus R_j$.

If $E_H(R_3,R_4)\ne\emptyset$, some edge joins $Q$ to,
say, $R_3$. Choose disjoint edges of these two types:
if the initial edges meet in $R_3$, another vertex there has
an external edge, which replaces one of the two edges.
Choose the paths in $Q$ from Table~\ref{tab:qcover} and
spanning paths in $R_3,R_4$ with these vertices as ends.

Otherwise $E_H(R_3,R_4)=\emptyset$, so $|N_Q(R_j)|\ge2$
for $j=3,4$. Choose $q_j\in N_Q(R_j)$ with $q_3\ne q_4$.
If $z\in N_Q(R_3)\cup N_Q(R_4)$, take one $q_j=z$;
the other can lie in $U_1\cup U_2$. Use the second cover
in Table~\ref{tab:qcover}. If $z$ is absent, take both
$q_j\in U_1\cup U_2$. A cross edge between $U_1,U_2$ permits
all four ends to be exposed. If both have internal edges, use
the edge of a set containing at most one $q_j$. The remaining
case, up to labels, has only an internal edge of $U_1$.
Then $E_H(U_2,R_3\cup R_4)\ne\emptyset$, since otherwise
$\{a,b',z\}$ separates $U_2\cup\{l_2\}$.
Choose one $q_j\in U_2$ and the other distinct. By
Table~\ref{tab:qcover} there are two disjoint paths covering $Q$
with $q_3,q_4$ among their ends. Joining these to spanning paths
of $R_3,R_4$ gives the required two paths.
\end{proof}

\subsection{The minimum counterexample}

\begin{proposition}\label{prop:order}
If Theorem~\ref{main} is false, a minimum counterexample satisfies $n\le16$.
\end{proposition}
\begin{proof}
Suppose $G$ is a minimum counterexample with $n\ge17$, chosen
with $|E(G)|$ maximum. By Subsection~\ref{sec:separations},
every $3$-cut is the neighborhood of a cubic vertex, and $G$
has no tight cut. If $v$ belongs to no $3$-cut, then $G-v$ is
$3$-connected, $(P_2\cup4P_1)$-free and $1$-tough: for each cut
$X$ of $G-v$, $c(G-v-X)<|X|+1$. Since $n-1\ge16$, $v\in O(G)$
by minimality.

Let $I$ be a maximum independent set, $p=|I|$ and $S=V(G)\setminus I$.
If $p\ge7$, then $|N_I(x)|\ge p-3\ge4$ for $x\in S$ by $(P_2\cup4P_1)$-freeness.
All cubic vertices lie in $I$, hence every $3$-cut is contained
in $S$ and $I\subseteq O(G)$. By Lemma~\ref{lem:omittable-degree}
and toughness, $(p-3)|S|\le e_G(I,S)\le4p$ and $|S|\ge p$.
Hence $p=7$, $|S|\le7$ and $n\le14$, a contradiction.

Thus $p\le6$. By Lemma~\ref{lem:omittable-degree}, every vertex
of degree at least four lies outside $O(G)$, hence in a $3$-cut,
and has a cubic neighbor. Theorem~\ref{thm:six-no-cuts} gives
$p\le5$. For $xy\notin E(G)$ with $x\ne y$, $G+xy$ is $1$-tough,
$3$-connected and $(P_2\cup4P_1)$-free: if adding $xy$ creates
an induced $P_2\cup4P_1$, then $\alpha(G)\ge6$.
By maximality of $|E(G)|$, $G+xy$ is Hamiltonian. Now
Theorem~\ref{thm:cubic-domination} gives $n\le16$, a contradiction.
\end{proof}

\section{The case \texorpdfstring{$n\le16$}{n <= 16}}\label{base}

\begin{proposition}\label{prop:finite}
Let $G$ be a non-Hamiltonian $1$-tough $3$-connected
$(P_2\cup4P_1)$-free graph with $n\le16$. Then $G\cong P$ or
$G\cong P^\triangle$.
\end{proposition}

\begin{proof}
Let $C$ be a longest cycle of $G$, $c=|V(C)|$ and $R=G-V(C)\ne\emptyset$.
For each component $H$ of $R$, put $A=N_C(H)$. Then $|A|\ge3$
and, for either orientation of $C$, $A\cap A^+=\emptyset$;
$A^+,A^-$ are independent and
anticomplete to $H$. Otherwise replace an edge of $C$ between
attachments, or $xx^+,yy^+$ ($x,y\in A$), by a path through
$H$ (and $x^+y^+$ in the latter case), yielding a longer cycle.
Hence $c\ge6$, so $7\le n\le16$.
If $|V(H)|\ge2$, then $|A|=3$ and $N_H[u]\cup N_H[v]=V(H)$
for every $uv\in E(H)$ by $(P_2\cup4P_1)$-freeness and the
independence of $A^+$. If $|V(H)|=2$, any two vertices of $A$
have distinct neighbors in $H$ by $\delta(G)\ge3$. Thus each
of the three paths on $C$ between consecutive vertices of $A$
has length at least three, and $c\ge9$.
If $|V(H)|\ge3$, there is a matching between $A$ and $V(H)$
of size three by K\H{o}nig's theorem and $3$-connectivity.
Let its ends in $H$ be $x_1,x_2,x_3$ in cyclic order of their
matched vertices on $C$, and let $D$ be a minimal tree in $H$
containing $x_1,x_2,x_3$. Since $C$ is longest,
the length of each corresponding arc is at least
$d_D(x_i,x_{i+1})+2$ (indices modulo three). Thus
$c\ge6+\sum_{i=1}^3 d_D(x_i,x_{i+1})=6+2|E(D)|\ge10$.

\medskip
\noindent\textbf{Enumeration of the attachments.}
For $6\le c<n$, label $C$ cyclically and enumerate the graphs $R$
satisfying the conditions above, with vertices in order of
nonincreasing degree. Put $D_i=N_C(i)$ for $i\in V(R)$ and
let $I$ be the set of isolated vertices in $R$ for which $D_i$
has been assigned. The necessary conditions are in
Table~\ref{tab:attachment}.

\begin{table}[htbp]
\centering
\caption{Conditions on the sets $D_i$.}
\label{tab:attachment}
\small
\begin{tabular}{ll}
\toprule
Condition & Restriction \\
\midrule
$i\in V(R)$ & $D_i\cap D_i^+=\emptyset$, $d_R(i)+|D_i|\ge3$ \\
$H$ a component, $|V(H)|\ge2$ & $\big|\bigcup_{i\in V(H)}D_i\big|=3$ \\
$i,j$ joined by a path of order $p$ in $R$ &
 $d_C(x,y)\ge p+1$ ($x\in D_i$, $y\in D_j$, $x\ne y$) \\
$i\ne j$ & $|D_i^+\cap D_j|\le1$ \\
$x\in N_C(I)$ & $|I\setminus N(x)|\le3$ \\
$\emptyset\ne X\subseteq V(R)$ & $|N_G(X)|\ge3$ \\
\bottomrule
\end{tabular}
\end{table}

Here $d_C$ is the distance on the cycle. The second row also
bounds every partial union by three. The third row follows by
replacing the shorter arc by the path through $R$ if the
inequality fails. In the fourth row, two common successors
allow replacing two edges of $C$ by paths through $i,j$,
giving a cycle of order $c+2$. The last two rows follow from
$(P_2\cup4P_1)$-freeness and $3$-connectivity.

Encode each $D_i$ by its binary mask. Among tuples equivalent
under the dihedral group of $C$ and permutations of interchangeable
vertices of $R$ (vertices with identical neighbors outside the
pair), a lexicographically least tuple satisfies:
$D_1=\min_{\sigma\in\mathrm{Dih}(C)}\sigma(D_1)$ and
$D_i\le D_j$ for interchangeable $i<j$. Enumerate only tuples
satisfying these two conditions.

\medskip
\noindent\textbf{Enumeration of the chords.}
For fixed $C,R$ and $(D_i)$, let $L$ contain their prescribed
edges. Let $U$ be obtained from $L$ by adding all chords of $C$
except those with both ends in $D_i^+$ or $D_i^-$ for some $i$.
Discard inconsistent assignments. Throughout the recursion,
$L\subseteq G\subseteq U$, where $C$ is a longest cycle of $G$.
The edges of $L$ are required and those of $E(U)\setminus E(L)$
are optional.

Put $J=E(U)\setminus E(L)$ and $A_I=V(U)\setminus N_U[I]$.
At each recursive call, apply Table~\ref{tab:branches} in order,
updating $J$ after deletions. The cycle search is exhaustive.
An induced $P_2\cup4P_1$ in $U$ can be eliminated only by
deleting its edge.

\begin{table}[htbp]
\centering
\caption{Rules for the recursion on $(L,U)$.}
\label{tab:branches}
\small
\begin{tabular}{>{\raggedright\arraybackslash}p{.46\linewidth}>{\raggedright\arraybackslash}p{.43\linewidth}}
\toprule
Condition & Action \\
\midrule
$I\subseteq V(U)$ independent, $|I|=4$ &
$U\leftarrow U-E(U[A_I])$ \\
$L\not\subseteq U$ or $\delta(U)<3$ & Reject \\
Cycle $D$ with $|V(D)|>c$ and optional edges $e_1,\ldots,e_q$ &
Recurse on $(L+\{e_1,\ldots,e_{j-1}\},U-e_j)$,
$1\le j\le q$; reject if $q=0$ \\
$\kappa(U)<3$ or $\tau(U)<1$ & Reject \\
Induced $P_2\cup4P_1$ in $U$ with edge $xy$ &
Recurse on $(L,U-xy)$ if $xy\in J$; otherwise reject \\
None of the above & Check $U\cong P$ or $U\cong P^\triangle$;
stop with an error otherwise \\
\bottomrule
\end{tabular}
\end{table}

The first rule is necessary since an independent $4$-set in $U$
is independent in any spanning subgraph. In the third rule,
the first edge of $E(D)\cap J$ absent from $G$ determines a
branch. Connectivity, toughness and minimum degree cannot
increase on deleting edges. In the last rule $U$ itself satisfies
all the conditions and, if isomorphic to $P$ or $P^\triangle$,
is cubic; every proper spanning subgraph has minimum degree
less than three. Each recursive call reduces $|E(U)|$.
Thus no admissible $G$ is omitted.

The C++17 implementation tests for longer cycles by path
extension, beginning at the least labeled vertex of $R$ on the
cycle, with state $(S,u)$ (unused allowed vertices and current
end). It first searches with at most one optional edge, then
without this restriction. The independent-set search may miss new restrictions after
deletions; the fifth rule tests all remaining induced copies.
See the supplementary material for the implementation.

\begin{table}[H]
\centering
\caption{Numbers of assignments, recursive calls and graphs found
(counted with multiplicity).}
\label{tab:enumeration}
\small
\begin{tabular}{rrrr@{\qquad}rrrr}
\toprule
$n$ & Assignments & Calls & Graphs & $n$ & Assignments & Calls & Graphs \\
\midrule
7 & 1 & 1 & 0 & 12 & 972 & 4,052 & 3 \\
8 & 2 & 2 & 0 & 13 & 6,974 & 17,201 & 0 \\
9 & 7 & 25 & 0 & 14 & 58,470 & 86,917 & 0 \\
10 & 30 & 251 & 1 & 15 & 508,009 & 585,100 & 0 \\
11 & 156 & 1,036 & 0 & 16 & 5,147,899 & 5,348,589 & 0 \\
\bottomrule
\end{tabular}
\end{table}

Table~\ref{tab:enumeration} gives one occurrence of $P$ ($n=10$)
and three of $P^\triangle$ ($n=12$).
\end{proof}

\Needspace{16\baselineskip}
\begin{samepage}
\begin{proof}[\textbf{Proof of Theorem~\ref{main}}]
Proposition~\ref{prop:examples} verifies the two exceptions.
If a counterexample exists, Proposition~\ref{prop:order} gives one
with $n\le16$, contrary to Proposition~\ref{prop:finite}.
\end{proof}

We also solve another open problem 7 of \cite{Sanka} in our another paper.

\medskip
\noindent\textbf{Data availability.}
The source code, output of the enumeration in
Table~\ref{tab:enumeration}, and instructions for reproducing
the computation are provided in the supplementary material.
\end{samepage}

\medskip
\noindent\textbf{Declarations.}
The authors declare that they have no competing interests.

\section*{Acknowledgements}

The proofs in this paper were assisted by language-model-based tools. We reviewed and refined the ideas and proofs provided by language-model-based tools, and wrote the paper. The authors take full responsibility for the content of this paper.

\bibliographystyle{unsrt}

\begin{thebibliography}{99}
\small
\setlength{\itemsep}{1.5pt}
\setlength{\parsep}{0pt}

\bibitem{Chvatal}
V. Chv\'atal, Tough graphs and hamiltonian circuits,
Discrete Math. 5 (1973) 215--228.

\bibitem{BauerBV}
D. Bauer, H.J. Broersma, H.J. Veldman, Not every $2$-tough graph is
Hamiltonian, Discrete Appl. Math. 99 (2000) 317--321.

\bibitem{BauerBS}
D. Bauer, H.J. Broersma, E. Schmeichel, Toughness in graphs---a survey,
Graphs Combin. 22 (2006) 1--35.

\bibitem{ChvatalErdos}
V. Chv\'atal, P. Erd\H{o}s, A note on Hamiltonian circuits,
Discrete Math. 2 (1972) 111--113.

\bibitem{BigalkeJung}
A. Bigalke, H.A. Jung, \"Uber Hamiltonsche Kreise und unabh\"angige
Ecken in Graphen, Monatsh. Math. 88 (1979) 195--210.

\bibitem{LiBZ}
B. Li, H.J. Broersma, S. Zhang, Forbidden subgraphs for hamiltonicity
of $1$-tough graphs, Discuss. Math. Graph Theory 36 (2016) 915--929.

\bibitem{ShiShan}
L. Shi, S. Shan, A note on hamiltonian cycles in $4$-tough
$(P_2\cup kP_1)$-free graphs, Discrete Math. 345 (2022) 113081.

\bibitem{XuLZ}
L. Xu, C. Li, B. Zhou, Hamiltonicity of $1$-tough
$(P_2\cup kP_1)$-free graphs, Discrete Math. 347 (2024) 113755.

\bibitem{OtaSanka}
K. Ota, M. Sanka, Some conditions for hamiltonian cycles in $1$-tough
$(K_2\cup kK_1)$-free graphs, Discrete Math. 347 (2024) 113841.

\bibitem{HuWS}
Z. Hu, J. Wang, C. Shen, A Fan-type condition for cycles in $1$-tough and
$k$-connected $(P_2\cup kP_1)$-free graphs, Appl. Math. Comput.
494 (2025) 129300.

\bibitem{Sanka}
M. Sanka, On Hamiltonian Cycles of 1-Tough
$(P_2\cup kP_1)$-Free Graphs, Graphs and Combinatorics (2026) 42:82.

\bibitem{Liu}
F. Liu, Every $2k$-connected $(P_2\cup kP_1)$-free graph with
toughness greater than one is hamiltonian-connected,
Bull. Korean Math. Soc. 63 (2026) 881--889.

\bibitem{XuCDT}
X. Xu, S. Chen, F. Dong, T. Tian, Sufficient conditions for
$(K_2\cup kK_1)$-free graphs to be Hamilton-connected,
arXiv:2607.11373 (2026).

\bibitem{Diestel}
R. Diestel, Graph Theory, fifth ed., Graduate Texts in
Mathematics, vol. 173, Springer, 2017.

\bibitem{BondyChvatal}
J.A. Bondy, V. Chv\'atal, A method in graph theory,
Discrete Math. 15 (1976) 111--135.

\end{thebibliography}

\end{document}